\documentclass[11pt,a4paper,leqno]{amsart}

\usepackage[T1]{fontenc}
\usepackage[utf8]{inputenc}
\usepackage[english]{babel}
\usepackage[margin=24mm,headheight=14pt,headsep=15pt]{geometry}
\usepackage{amsmath,amssymb,amsthm,mathtools}
\usepackage{newtxtext,newtxmath}
\usepackage[final]{microtype}
\usepackage{graphicx,tikz}
\usetikzlibrary{arrows.meta,calc}
\usepackage[unicode,bookmarksnumbered,bookmarksopen,hidelinks]{hyperref}

\hypersetup{
  pdftitle={An Answer to Stein's Open Problem on Weak (1,1) Bounds for Rough Maximal Operators},
  pdfauthor={Yanping Chen, Zhengyang Ji, Xuanxiang Wang},
  pdfsubject={A counterexample in every dimension and a weak type (1,1) estimate in the plane},
  pdfkeywords={rough maximal operators, weak type (1,1), rough kernels, dyadic radii}
}

\allowdisplaybreaks[1]
\numberwithin{equation}{section}
\newtheorem{theorem}{Theorem}[section]
\newtheorem{lemma}[theorem]{Lemma}
\newtheorem{knownthm}{Theorem}

\theoremstyle{definition}
\newtheorem{question}[theorem]{Question}
\newtheorem{remark}[theorem]{Remark}

\newcommand{\thmref}[1]{Theorem~\ref{#1}}
\newcommand{\lemref}[1]{Lemma~\ref{#1}}
\newcommand{\Fig}[1]{Figure~\ref{#1}}
\newcommand{\R}{\mathbb R}
\newcommand{\Z}{\mathbb Z}
\newcommand{\E}{\mathbb E}
\newcommand{\Prob}{\mathbb P}
\newcommand{\G}{\mathcal G}
\newcommand{\D}{\mathcal D}
\newcommand{\M}{\mathcal M}
\newcommand{\dd}{\,d}
\newcommand{\norm}[1]{\lVert #1\rVert_1}
\DeclareMathOperator{\Var}{Var}

\definecolor{ink}{HTML}{212D3B}
\definecolor{steel}{HTML}{386592}
\definecolor{water}{HTML}{DCEAF8}
\definecolor{ice}{HTML}{F2F6F9}
\definecolor{rust}{HTML}{AC412C}
\definecolor{apricot}{HTML}{F8E4DA}
\definecolor{gridgray}{HTML}{718599}
\newenvironment{artwork}{\par\begin{figure}[htbp]\centering}{\end{figure}\par}
\newcommand{\legendline}[2]{\caption{#2}\label{#1}}
\tikzset{art/.style={font=\fontsize{8.6}{11}\selectfont,line cap=round,line join=round,
 text=ink,draw=ink,>=Stealth},dim/.style={<->,thin,draw=ink,>=Stealth},
 xx/.style={draw=gridgray,thin,densely dashed},smalltxt/.style={font=\fontsize{7.9}{10}\selectfont}}

\title[Stein's weak $(1,1)$ problem for rough maximal operators]
{An Answer to Stein's Open Problem on\\
Weak $(1,1)$ Bounds for Rough Maximal Operators}

\author[Yanping Chen]{Yanping Chen$^{\ast}$}
\address{Yanping Chen, Department of Mathematics, Northeastern University,
Shenyang 110004, China}
\email{yanpingch@126.com}

\author{Zhengyang Ji}
\address{Zhengyang Ji, Department of Mathematics, Northeastern University,
Shenyang 110004, China}
\email{zhengyang.ji.zjut@gmail.com}

\author{Xuanxiang Wang}
\address{Xuanxiang Wang, Department of Mathematics, Northeastern University,
Shenyang 110004, China}
\email{2551874694@qq.com}

\thanks{$^{\ast}$Yanping Chen is the corresponding author.}
\date{}

\begin{document}

\begin{abstract}
We consider the rough maximal operator
\begin{align*}
 M_\Omega f(x)=\sup_{r>0}r^{-n}\int_{|y|<r}|f(x-y)|\,|\Omega(y)|\,dy.
\end{align*}
A longstanding open problem of E.~M. Stein asks whether $M_\Omega$ is of weak type
$(1,1)$ under the sole assumption that $\Omega\in L^1(\mathbb S^{n-1})$. We give a negative answer to the open problem.
On the other hand, we prove that $M_\Omega$ is of weak type $(1,1)$ in the plane
if $\Omega\in L(\log^+L)^{1/2}(\mathbb S^1)$.
This lowers the logarithmic exponent in Christ and Rubio de Francia's
planar theorem from~$1$ to~$1/2$.
\end{abstract}

\maketitle

\section{Introduction}

In recent decades, much attention has been devoted to operators related to
Calder\'on--Zygmund singular integrals whose kernels lack the smoothness
required in the classical theory. The study of the boundedness of rough
singular integral operators goes back to the 1956 paper of Calder\'on and
Zygmund~\cite{CZ} on singular integrals with homogeneous kernels.

Let $\mathbb R^n$ be the $n$-dimensional Euclidean space, $n\ge2$, and let
$\mathbb S^{n-1}=\{x\in\mathbb R^n:|x|=1\}$ be the unit sphere in $\mathbb R^n$.
Let $\Omega\in L^1(\mathbb S^{n-1})$ and extend $\Omega$ to
$\mathbb R^n\setminus\{0\}$ by homogeneity of degree zero.
For a measurable function $f$ on $\mathbb R^n$ and $r>0$, set
\begin{align}\label{eq:maximal}
 A_r^\Omega f(x)=r^{-n}\int_{|y|<r}|f(x-y)|\,|\Omega(y)|\,dy,\qquad
 M_\Omega f(x)=\sup_{r>0} A_r^\Omega f(x).
\end{align}

It follows from the method of rotations of Calder\'on and Zygmund~\cite{CZ}
that $M_\Omega$ extends to a bounded operator on $L^p(\mathbb R^n)$ for every
$p>1$ whenever $\Omega\in L^1(\mathbb S^{n-1})$.
Since $M_\Omega$ is a variant of the Hardy--Littlewood maximal function,
one might expect it to be of weak type $(1,1)$ as well.
The method of rotations does not give this conclusion directly, since
weak $L^1$ is not normable.

R.~Fefferman~\cite{FS} proved that $M_\Omega$ is of weak type $(1,1)$
when $\Omega$ satisfies an $L^1$-Dini condition, in which case the classical
Calder\'on--Zygmund argument applies.
The conclusion still holds if $\Omega$, regarded as a function on
$\mathbb S^{n-1}$, has finite $L^1$ entropy. This means that there are
geodesic balls $B_j$ on $\mathbb S^{n-1}$ and positive numbers $c_j$ such that
\begin{align*}
 |\Omega|\le\sum_j c_j|B_j|^{-1}\chi_{B_j},\qquad
 \sum_j c_j\big[1+\log^+(1/c_j)\big]<\infty,
\end{align*}
where $|B_j|$ denotes the surface measure of $B_j$.
An $L^1$-Dini condition on $\Omega$ implies that $\Omega$ has finite
$L^1$ entropy (see~\cite{FS}). In dimension two, S.~Hudson~\cite{Hu}
proved that $M_\Omega$ is of weak type $(1,1)$ under the sole size condition
$\Omega\in L^1(\mathbb S^1)$, assuming in addition that $\Omega$ is monotone
with respect to some choice of origin on $\mathbb S^1$ and satisfies a
further technical condition.

M.~Christ~\cite{C3} used the $TT^*$ method to prove that $M_\Omega$ is
of weak type $(1,1)$ on $\mathbb R^2$ whenever $\Omega\in L^q(\mathbb S^1)$
for some $q>1$. In 1988, M.~Christ and J.~L. Rubio de Francia~\cite{CR}
combined a refined geometric argument with the $TT^*$ method to obtain a
weak type $(1,1)$ bound for $M_\Omega$ under the assumption that
$\Omega\in L\log^+L(\mathbb S^{n-1})$. We recall their result.

\begin{knownthm}[Christ and Rubio de Francia~\cite{CR}]\label{thm:A}
Let $n\ge2$ and $\Omega\in L\log^+L(\mathbb S^{n-1})$.
Then $M_\Omega$ is of weak type $(1,1)$. That is, for every $\lambda>0$
and every $f\in L^1(\mathbb R^n)$,
\begin{align*}
 \lambda\big|\{x\in\mathbb R^n:M_\Omega f(x)>\lambda\}\big|
 \le C_n\big(1+\|\Omega\|_{L\log^+L}\big)\|f\|_1.
\end{align*}
\end{knownthm}

For $\alpha>0$, the class $L(\log^+L)^\alpha(\mathbb S^{n-1})$ consists
of all measurable functions $\Omega$ such that
\begin{align*}
 \|\Omega\|_{L(\log^+L)^\alpha}:=
 \int_{\mathbb S^{n-1}}|\Omega(\theta)|\big(\log(2+|\Omega(\theta)|)\big)^\alpha\,d\sigma(\theta)<\infty.
\end{align*}
When $\alpha=1$, we write $\|\Omega\|_{L\log^+L}$ for this quantity.
Here $d\sigma$ denotes surface measure on the sphere,
$\log^+t=\max\{\log t,0\}$ for $t>0$, and $\log^+0=0$.
For $0<\alpha_2<\alpha_1$, all the following inclusions are strict.
\begin{align*}
 \bigcup_{q>1}L^q(\mathbb S^{n-1})
 \subsetneq L(\log^+L)^{\alpha_1}(\mathbb S^{n-1})
 \subsetneq L(\log^+L)^{\alpha_2}(\mathbb S^{n-1})
 \subsetneq L^1(\mathbb S^{n-1}).
\end{align*}

Christ and Rubio de Francia~\cite{CR} pointed out that it was then unknown
whether the conclusion of Theorem~\ref{thm:A} held for every
$\Omega\in L^1(\mathbb S^{n-1})$. E.~M. Stein explicitly raised the following
question in his monograph~\cite[Chapter~II, \S5.19, p.~83]{St}.

\begin{question}\label{q:stein}
Is $M_\Omega$ of weak type $(1,1)$ under the sole assumption that
$\Omega\in L^1(\mathbb S^{n-1})$?
\end{question}

Stein emphasized this question again in~\cite[p.~1139]{St1}.
It also appears in the textbook of Grafakos~\cite{Graf14}, the 1999
survey of Grafakos and Stefanov~\cite[Problem~8]{GS}, and the 2001
monograph of Duoandikoetxea~\cite[p.~88]{Duo01}.
Recently, Chen and Ji~\cite{CJ} obtained weak type $(1,1)$ estimates under
a Hausdorff--Choquet space condition on the distribution of $\Omega$ on the sphere.

Our first theorem gives a negative answer to Question~\ref{q:stein}.

\begin{theorem}\label{thm:negative}
For every $n\ge2$, there exist a nonnegative even function
$\Omega\in L^1(\mathbb S^{n-1})$ and a nonnegative function
$f\in L^1(\mathbb R^n)$ vanishing outside $Q_n=[0,1)^n$ such that
$\|\Omega\|_1=\|f\|_1=1$ and
\begin{align}\label{main}
 \limsup_{\substack{r\downarrow0\\ r\in 2^{\mathbb Z}}} A_r^\Omega f(x)=+\infty
 \qquad\text{for almost every }x\in Q_n.
\end{align}
In particular, $M_\Omega$ is not of weak type $(1,1)$.
\end{theorem}

Thus the logarithmic factor in Theorem~\ref{thm:A} cannot be dropped
altogether. Can the exponent $1$ be lowered? Our second theorem shows
that in dimension two it can be lowered to $1/2$.

\begin{theorem}\label{thm:main}
Let $\Omega\in L(\log^+L)^{1/2}(\mathbb S^1)$.
Then $M_\Omega$ is of weak type $(1,1)$ on $\mathbb R^2$. That is,
for every $\lambda>0$ and every $f\in L^1(\mathbb R^2)$,
\begin{align}\label{od}
 \lambda\big|\{x\in\mathbb R^2:M_\Omega f(x)>\lambda\}\big|
 \le C\big(1+\|\Omega\|_{L(\log^+L)^{1/2}}\big)\|f\|_1.
\end{align}
More precisely,
\begin{align}\label{eq:hom}
 \|M_\Omega f\|_{1,\infty}\le C A(\Omega)\|f\|_1,
\end{align}
where
\begin{align*}
 A(\Omega)=\int_{\mathbb S^1}|\Omega(\theta)|
 \sqrt{\log\left(2+\frac{|\Omega(\theta)|}{\|\Omega\|_1}\right)}\,d\sigma(\theta)
 \quad(\Omega\ne0),\qquad A(0)=0.
\end{align*}
\end{theorem}

\begin{remark}
\textup{(i)} For $\Omega$ and $f$ as in Theorem~\ref{thm:negative},
Tonelli's theorem and integration in polar coordinates give, for each fixed $r>0$,
\begin{align*}
 \int_{\mathbb R^n} A_r^\Omega f(x)\,dx
 =\frac{\|f\|_1}{r^n}\int_{\mathbb S^{n-1}}\Omega(\theta)\,d\sigma(\theta)
 \int_0^r t^{n-1}\,dt=\frac1n.
\end{align*}
Thus, outside a single null set, the averages are finite for all dyadic radii.
The divergence in~\eqref{main} occurs as the radius tends to zero.

\smallskip
\textup{(ii)} Theorem~\ref{thm:main} imposes no smoothness or cancellation
condition on $\Omega$. Since
\begin{align*}
 L\log^+L(\mathbb S^1)\subsetneq L(\log^+L)^{1/2}(\mathbb S^1),
\end{align*}
Theorem~\ref{thm:main} improves upon Theorem~\ref{thm:A} in dimension two.
\end{remark}

There are two main difficulties in addressing Stein's question.
The assumption $\Omega\in L^1(\mathbb S^{n-1})$ gives very little control
over the size of the kernel. Moreover, weak $L^1$ is not normable, so
one cannot apply the triangle inequality and the method of rotations
as in the proof of the strong type estimates.

\subsection*{Outline of the proof of Theorem~\ref{thm:negative}}
The key to the counterexample is to choose, at each point, a single dyadic
radius at which the contributions of spherical caps of different sizes
with a common axis add up. We reduce the problem to estimating averages
over dyadic rectangles. Since a dyadic interval is determined by an initial
string of binary digits, we can pair digits of the two coordinates to
narrow down the choice of radius at each step while preserving the rectangle
averages already obtained. Taking weighted sums of the resulting kernels
and functions separately gives~\eqref{main}.

\subsection*{Outline of the proof of Theorem~\ref{thm:main}}
Establishing weak type $(1,1)$ bounds for integral operators with rough
kernels has long been a difficult problem in harmonic analysis.
For instance, suppose that $\int_{\mathbb S^{n-1}}\Omega\,d\sigma=0$
and consider the homogeneous singular integral operator
\begin{align*}
 T_\Omega f(x)=\operatorname{p.v.}\int_{\mathbb R^n}
       \frac{\Omega(x-y)}{|x-y|^n}f(y)\,dy.
\end{align*}
For sufficiently smooth $\Omega$, Calder\'on and Zygmund~\cite{CZ1}
proved that $T_\Omega$ is of weak type $(1,1)$ by means of the classical
Calder\'on--Zygmund decomposition. Their argument breaks down when the
kernel lacks sufficient smoothness.
In 1988, Christ and Rubio de Francia~\cite{CR} and Hofmann~\cite{Ho}
independently obtained weak type bounds in the plane by the $TT^*$ method.
The former treated the case $\Omega\in L\log^+L(\mathbb S^1)$, while the
latter obtained bounds uniform in the truncation parameter for
$\Omega\in L^q(\mathbb S^1)$, $q>1$.
In 1996, Seeger~\cite{Seeger96} combined a microlocal decomposition with
the $TT^*$ method to prove that $T_\Omega$ is of weak type $(1,1)$ in
every dimension $n\ge2$ for $\Omega\in L\log^+L(\mathbb S^{n-1})$.
Tao~\cite{T} subsequently extended this result to homogeneous groups.

Christ and Rubio de Francia~\cite{CR} and Seeger~\cite{Seeger96} obtained
weak type $(1,1)$ bounds for $M_\Omega$ and $T_\Omega$, respectively,
under the assumption $\Omega\in L\log^+L(\mathbb S^{n-1})$.
For a convolution operator of the form $T_\Omega^{js}b=K_\Omega^{js}*b$,
write $\widetilde K(x)=\overline{K(-x)}$. In a $TT^*$ argument, the
elementary estimates
\begin{align*}
 \|K*b\|_2^2
 &=\langle\widetilde K*K*b,b\rangle
 \le\|\widetilde K*K\|_\infty\|b\|_1^2,\\
 \|\widetilde K*K\|_\infty&\le\|K\|_q\|K\|_{q'}
\end{align*}
alone would require control of both the $L^q$ and the $L^{q'}$ norms of
$\Omega$ when $K(x)=\Omega(x/|x|)\omega_{js}(|x|)$, where $1/q+1/q'=1$.
Christ and Rubio de Francia first exploit the cancellation of the bad
functions to obtain decay for bounded kernels. They then decompose
$\Omega$ according to its size. On the $i$th level, summing the $L^1$
estimates separately over the relative scales $s\le Ni$ gives a factor of $i$.

To reduce this factor to $\sqrt i$, we sum over the levels at each fixed
scale before taking the supremum. The proof proceeds in the following steps.

\begin{enumerate}
\item We apply the Calder\'on--Zygmund decomposition to $f$ and write
$f=g+\sum_Q b_Q$, where $g\in L^\infty$ and each $b_Q$ satisfies the
usual size, support and cancellation conditions. This reduces the problem
to estimating the contribution of the bad part
$\sum_s B_s=\sum_s\sum_{\ell(Q)=2^s}b_Q$.

\item We decompose $\Omega$ into dyadic level sets. Put $A_0=\{|\Omega|<1\}$
and $A_i=\{2^{i-1}\le|\Omega|<2^i\}$ for $i>0$.
The assumption $\Omega\in L(\log^+L)^{1/2}(\mathbb S^1)$ gives
\begin{align*}
 \sum_{i\ge1}\sqrt i\,2^i|A_i|<\infty.
\end{align*}

\item Following~\cite{CR}, we split the relative scales into the two
ranges $s\le Ni$ and $s>Ni$. For $s>Ni$, the $L^2$ decay at a fixed
relative scale offsets the factor $2^i$ from the $i$th level.
For $s\le Ni$, we sum the convolutions over the levels before taking
the supremum over the common scale index $j$.

\item At the intermediate scales, we select rays for each bad cube
in the plane of slopes and intercepts. We write the retained function as the sum of its grid average and a
function of mean zero on each grid interval in the slope variable. For the mean-zero part, we use the separation of the bad cubes to
estimate the cross terms. For the grid average, we use an inclusion between
annular sectors and a Sobolev estimate of order $1/2$ in the slope variable.
These three steps are carried out in Lemmas~\ref{lem:select-sum},
\ref{lem:cancel-sum} and~\ref{lem:avg-sum}, respectively.
\end{enumerate}

We prove Theorems~\ref{thm:negative} and~\ref{thm:main} in
Sections~\ref{sec:negative} and~\ref{sec:weak}, respectively.

\subsection*{Notation}
We write $S^{n-1}=\mathbb S^{n-1}$, $Q_n=[0,1)^n$ and
$2^{\mathbb Z}=\{2^j:j\in\mathbb Z\}$.
For a measurable set $E$, $\chi_E$ and $|E|$ denote its characteristic
function and its measure, respectively.
We denote by $v_k$ the volume of the unit ball in $\mathbb R^k$ and set $v_0=1$.
We write $\mathbb P$, $\mathbb E$ and $\operatorname{Var}$ for probability,
expectation and variance, respectively.
For $x\ne0$, we write $x'=x/|x|$. For a multi-index
$\alpha=(\alpha_1,\dots,\alpha_n)\in\mathbb Z_+^n$, set
\begin{align*}
 |\alpha|=\alpha_1+\dots+\alpha_n,\qquad x^\alpha=x_1^{\alpha_1}\dots x_n^{\alpha_n},\qquad
 D^\alpha=\left(\frac{\partial}{\partial x_1}\right)^{\alpha_1}\dots
           \left(\frac{\partial}{\partial x_n}\right)^{\alpha_n}.
\end{align*}
We use $\|\cdot\|_1$ for the $L^1$ norm and write
$\|\Omega\|_1=\int_{\mathbb S^{n-1}}|\Omega|\,d\sigma$ and
$\|v\|_{1,\infty}=\sup_{\lambda>0}\lambda|\{x:|v(x)|>\lambda\}|$.
We denote the Fourier transform and its inverse by $\mathcal F$ and
$\mathcal F^{-1}$, respectively, with the normalization
$\widehat f(\xi)=\mathcal Ff(\xi)=\int f(x)e^{-2\pi i x\cdot\xi}\,dx$.
The letter $C$ denotes a positive constant independent of the main
parameters and may change from line to line. We write $X\lesssim Y$ if
$X\le CY$ and $X\simeq Y$ if $X\lesssim Y\lesssim X$.
When the constants depend only on $n$, we write $X\lesssim_n Y$ and
$X\asymp_n Y$, respectively.

\section{Construction of the counterexample}\label{sec:negative}

In this section we prove \thmref{thm:negative}. We first compare the integrals associated with spherical caps to averages over dyadic rectangles.
We then construct a function and choose a common radius at which the contributions from all the rectangles add up.

\subsection{Spherical caps and dyadic rectangles}
Write $y=(y_1,y_\perp)$, where $y_\perp=(y_2,\ldots,y_n)$.
Let $\rho_2=1$ and $\rho_n=2$ for $n\ge3$. For each integer $j\ge0$, define
\begin{align}\label{caps}
 C_j(y)=2^{(n-1)j}\chi_{\{|y_\perp|\le \rho_n2^{-j}|y_1|\}} ,
 \qquad y\ne0 .
\end{align}
On the sphere, the support of $C_j$ consists of two caps centered at $\pm e_1$, where $e_1=(1,0,\ldots,0)$.

\begin{artwork}
\begin{tikzpicture}[art,x=1cm,y=1cm]
 \begin{scope}[shift={(-3.56,0)}]
  \def\rad{1.87}
  \foreach \a/\tone in {45/water,26.56505/steel!43!white,14.03624/steel!75!white}{
    \foreach \s in {0,180}{
      \begin{scope}[rotate=\s]
      \path[fill=\tone,draw=steel,line width=.55pt] (0,0) -- (-\a:\rad)
        arc[start angle=-\a,end angle=\a,radius=\rad] -- cycle;
      \end{scope}
    }
  }
  \draw[ink] (0,0) circle (\rad);
  \draw[->,thin] (-2.15,0)--(2.32,0) node[right] {$y_1$};
  \draw[->,thin] (0,-2.03)--(0,2.12) node[right] {$y_2$};
  \fill[ink] (0,0) circle (.95pt);
  \foreach \a/\v/\dy in {45/0/1.62,26.56505/1/1.06,14.03624/2/.48}{
     \draw[steel,thin] (\a:1.70)--(2.14,\dy)--(2.32,\dy)
      node[right,text=ink,inner sep=1.2pt] {$j=\v$};
  }
 \end{scope}
 \begin{scope}[shift={(.92,-1.45)},x=4.24cm,y=.429cm]
  \path[fill=steel!75!white,draw=none] (0,0) rectangle (.25,7);
  \path[fill=steel!43!white,draw=none] (.25,0) rectangle (.5,3);
  \path[fill=water,draw=none] (.5,0) rectangle (1,1);
  \draw[steel,line width=.96pt] (0,7)--(.25,7)--(.25,3)--(.5,3)--(.5,1)--(1,1)--(1,0)--(1.16,0);
  \draw[thin,->] (0,-.06)--(0,8.03);
  \node[above right,inner sep=1.3pt] at (0,7.58) {$C_0+C_1+C_2$};
  \draw[thin,->] (-.02,0)--(1.23,0) node[below] {$s$};
  \foreach \x/\v in {0/0,.25/{\tfrac14},.5/{\tfrac12},1/1}
    \draw[thin] (\x,0)--++(0,-.13) node[below,inner sep=2pt] {$\v$};
  \foreach \yy in {1,3,7}
    \draw[thin] (0,\yy)--++(-.018,0) node[left,inner sep=2pt] {$\yy$};
  \foreach \x/\y in {.25/7,.5/3,1/1} \fill[ink] (\x,\y) circle (1.05pt);
 \end{scope}
\end{tikzpicture}
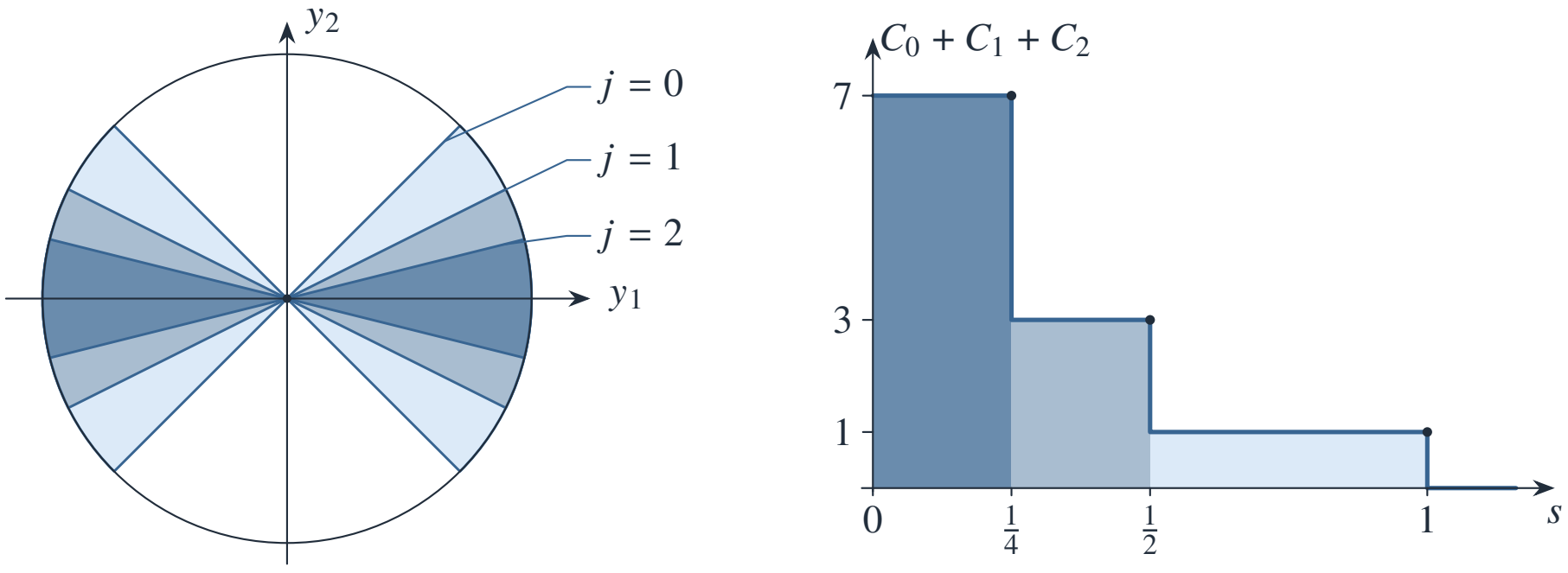
\legendline{fig:cones}{Three pairs of planar sectors with a common axis. The graph on the right gives the sum of the three kernels as a function of the slope $s=|y_2|/|y_1|$. All three contribute in the narrowest sectors, where the sum is $1+2+4=7$.}
\end{artwork}

We first show that the integral of $C_j$ over the sphere is bounded above and below by positive constants independent of $j$.
Here and below, $\|\cdot\|_1$ denotes the $L^1$ norm on the domain in question, and $A\asymp_n B$ means that
$c_nB\le A\le C_nB$ for some constants $c_n,C_n>0$ depending only on $n$.
Let $v_k$ denote the volume of the unit ball in $\R^k$, with the convention that $v_0=1$.

For $w\in\R^{n-1}$, put $s=1+|w|^2$.
The parametrizations $w\mapsto(\pm1,w)/\sqrt{s}$ of the two hemispheres have the same Gram matrix
$s^{-1}I-s^{-2}ww^{\mathsf T}$, whose determinant is
$s^{-(n-1)}(1-|w|^2/s)=s^{-n}$. Thus
\begin{align}\label{mass}
 \norm{C_j}
 =2\cdot2^{(n-1)j}\int_{|w|\le\rho_n2^{-j}}(1+|w|^2)^{-n/2}\dd w
 \asymp_n 1 .
\end{align}
In the last step we used the fact that the domain of integration has volume $v_{n-1}\rho_n^{n-1}2^{-(n-1)j}$
and that $1\le1+|w|^2\le5$ throughout this domain.

Fix integers $L\ge1$ and $b\ge0$. We shall use $d$ pairs of caps and choose a radius from a set of $H$ candidates. Set
\begin{align}\label{parameters}
 d=2^L,\qquad H=(L+1)^d,\qquad j_i=6H(i-1),\quad k_i=j_i+2
 \quad(1\le i\le d).
\end{align}
Let
\begin{align*}
 \Theta_L=\frac1d\sum_{i=1}^d C_{j_i}.
\end{align*}
By nonnegativity and~\eqref{mass}, $\|\Theta_L\|_1\asymp_n1$.
The gaps between successive $j_i$ ensure that different pairs of caps use disjoint sets of binary digits of the second coordinate.
The parameter $b$ controls the size of the candidate radii and does not enter the definition of $\Theta_L$.

Let $Q=Q_2$ and write $x=(z,\xi)$, where $z=(u,v)\in\R^2$ and $\xi\in\R^{n-2}$.
We extend each function $F$ on $Q$ by zero outside $Q$. For every integer $\ell\ge0$, put
\begin{align*}
 \widetilde F(x)=F(z)\chi_{[0,1)^{n-2}}(\xi),\quad
 U_\ell=[2^{-\ell}/4,1-2^{-\ell}/4]^{n-2},\quad
 \gamma_n=2^{-3n}v_{n-2}.
\end{align*}
Thus any displacement of length less than $2^{-\ell}/4$ leaves a point $\xi\in U_\ell$ inside the unit cube.
When $n=2$, we take $\widetilde F=F$, omit the condition $\xi\in U_\ell$, and set $|U_\ell|=1$.

For $t\in[0,1)$, let $I_\ell(t)$ be the half-open dyadic interval of length $2^{-\ell}$ containing $t$, that is,
$I_\ell(t)=2^{-\ell}[\lfloor2^\ell t\rfloor,\lfloor2^\ell t\rfloor+1)$.
For $z=(u,v)\in Q$, define
\begin{align}\label{rect}
 R_i(\ell,z)=I_\ell(u)\times I_{\ell+k_i}(v),\qquad
 H_i(\ell,z)=\frac1{|R_i(\ell,z)|}\int_{R_i(\ell,z)} F(z')\dd z'.
\end{align}
Thus $H_i(\ell,z)$ is the average of $F$ over $R_i(\ell,z)$. We suppress the dependence on $F$ in the notation.

\begin{artwork}
\begin{tikzpicture}[art,x=1cm,y=1cm]
 \path[draw=steel,fill=water] (0,0) rectangle (8.1,2.0);
 \path[draw=steel,fill=steel!35!white] (0,1.0) rectangle (8.1,1.5);
 \path[draw=steel,fill=steel!75!white] (0,1.0) rectangle (8.1,1.125);
 \draw[xx] (2.64,-.12)--(2.64,2.13);
 \fill[rust] (2.64,1.065) circle(2.1pt);
 \node[below left,rust,inner sep=2pt] at (2.64,1.02) {$z$};
 \draw[dim] (0,-.23)--node[below] {$I_\ell(u)$} (8.1,-.23);
 \foreach \t/\y/\b in {i/.4/.19,{i+1}/1.36/1.96,{i+2}/1.06/1.035}
    \draw[steel,thin] (7.66,\y)--(8.24,\y)--(8.93,\b)--(9.13,\b)
       node[right,inner sep=2pt] {$R_{\t}(\ell,z)$};
\end{tikzpicture}
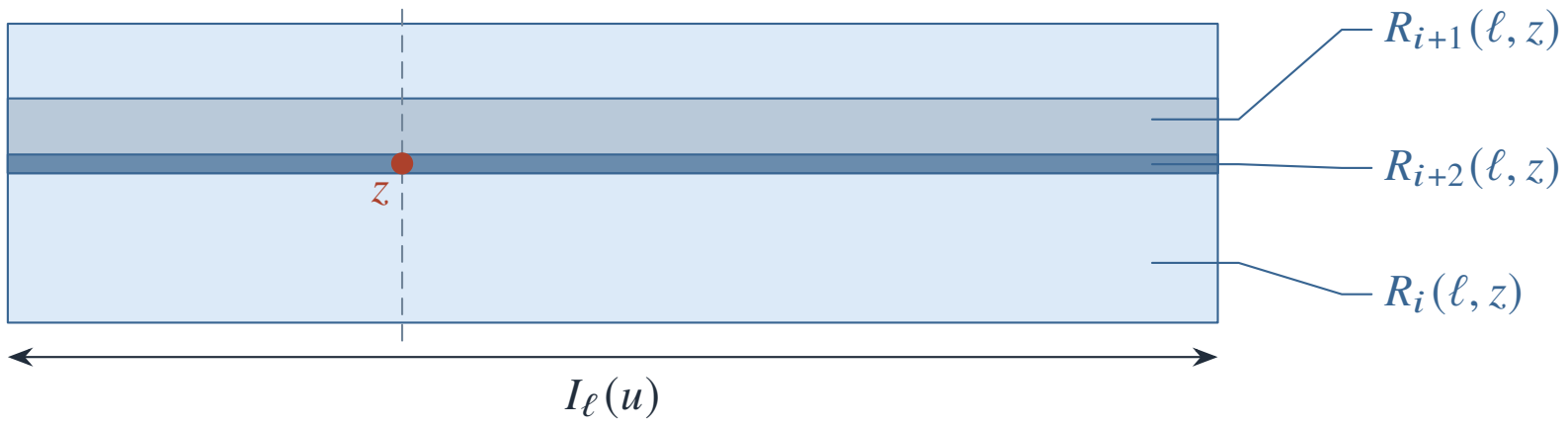
\legendline{fig:nested}{All the rectangles contain $z$ and have the same projection onto the horizontal axis. Their projections onto the vertical axis form a nested family of dyadic intervals. The short sides are exaggerated for clarity.}
\end{artwork}

For $z=(u,v)\in Q$, write the binary expansions
\begin{align*}
 u=\sum_{p\ge1}u_p2^{-p},\qquad v=\sum_{p\ge1}v_p2^{-p},
 \qquad u_p,v_p\in\{0,1\}.
\end{align*}
For dyadic rationals we always use the expansion ending in zeros.
We say that $F$ does not use a given digit if changing that digit alone leaves the value of $F$ unchanged.

\begin{lemma}\label{lem:geom}
Let $\ell\ge0$ be an integer and let $h=2^{-\ell}$. Suppose that $F\ge0$ depends on only finitely many binary digits
and uses neither $u_{\ell+1}$ nor $u_{\ell+2}$. Then for every $z\in Q$ and $\xi\in U_\ell$,
\begin{align}\label{geom}
 (A_{2h}^{C_{j_i}}\widetilde F)(z,\xi)\ge \gamma_n H_i(\ell,z)
                 \qquad (1\le i\le d).
\end{align}
\end{lemma}

\begin{proof}
Divide $I_\ell(u)$ into four equal subintervals. If $u$ lies in the left half, let $I'$ be the rightmost quarter.
Otherwise, let $I'$ be the leftmost quarter. Write $J_i=I_{\ell+k_i}(v)$, so that $|J_i|=h2^{-j_i}/4$.
The four subintervals correspond to the four possible values of $(u_{\ell+1},u_{\ell+2})$.
We can translate any one of these subintervals onto any other by changing only these two digits. Since $F$ is unchanged under each such translation, we have
\begin{align}\label{quarter}
 \int_{I'\times J_i} F=\frac14\int_{R_i(\ell,z)}F
             =\frac{h^2 2^{-j_i}}{16}\,H_i(\ell,z).
\end{align}

\begin{artwork}
\begin{tikzpicture}[art,x=.85cm,y=.85cm]
 \begin{scope}[shift={(-3.08,.5)}]
  \clip (-2.12,-2.1) rectangle (2.12,2.1);
  \foreach \s in {0,180}{
   \begin{scope}[rotate=\s]
   \path[fill=water,draw=steel] (0,0)--(-26.565:1.91)
    arc[start angle=-26.565,end angle=26.565,radius=1.91]--cycle;
   \end{scope}
  }
  \draw[thin,ink] (0,0) circle (1.91);
  \draw[->,thin] (0,0)--(112:1.91) node[pos=.53,right] {$2h$};
  \draw[thin,ink] (-.358,-.048)rectangle(.597,.0714);
  \path[draw=rust,fill=rust] (.358,-.048)rectangle(.597,.0714);
  \fill[ink] (0,0)circle(1.25pt) node[below,inner sep=2pt] {$z$};
 \end{scope}
 \begin{scope}
  \clip (-.48,-1.2) rectangle (8.35,2.23);
  \path[draw=steel,fill=water] (3,.4)--(8.7,3.25)--(8.7,-2.45)--cycle;
  \path[draw=steel,fill=water] (3,.4)--(-1,2.4)--(-1,-1.6)--cycle;
 \end{scope}
 \path[draw=rust,fill=apricot] (6,0) rectangle (8,1);
 \draw (0,0) rectangle (8,1);
 \foreach \x in {2,4}{\draw[xx] (\x,0)--(\x,1);}
 \draw[rust,line width=.9pt] (6,0) rectangle (8,1);
 \draw[thin,dotted] (0,.4)--(8,.4);
 \fill[ink] (3,.4) circle(1.55pt) node[above,inner sep=2pt] {$z$};
 \fill[rust] (7.38,.69) circle(1.5pt) node[right,inner sep=1.5pt] {$z'$};
 \node[rust,anchor=west] at (6.1,.3) {$I'\!\times\! J_i$};
 \draw[dim] (0,1.47)--node[above] {$h$}(8,1.47);
 \draw[dim] (-.28,0)--(-.28,1);
 \node[anchor=east] at (-.3,1.1) {$|J_i|$};
 \draw[xx] (3,.4)--(3,-.57) (6,0)--(6,-.57);
 \draw[dim] (3,-.44)--node[below,fill=white,inner sep=1.3pt] {$\ge h/4$} (6,-.44);
 \foreach \p/\lab in {1/00,3/01,5/10,7/11}
  \node[smalltxt] at (\p,-1.19){$\lab$};
\end{tikzpicture}
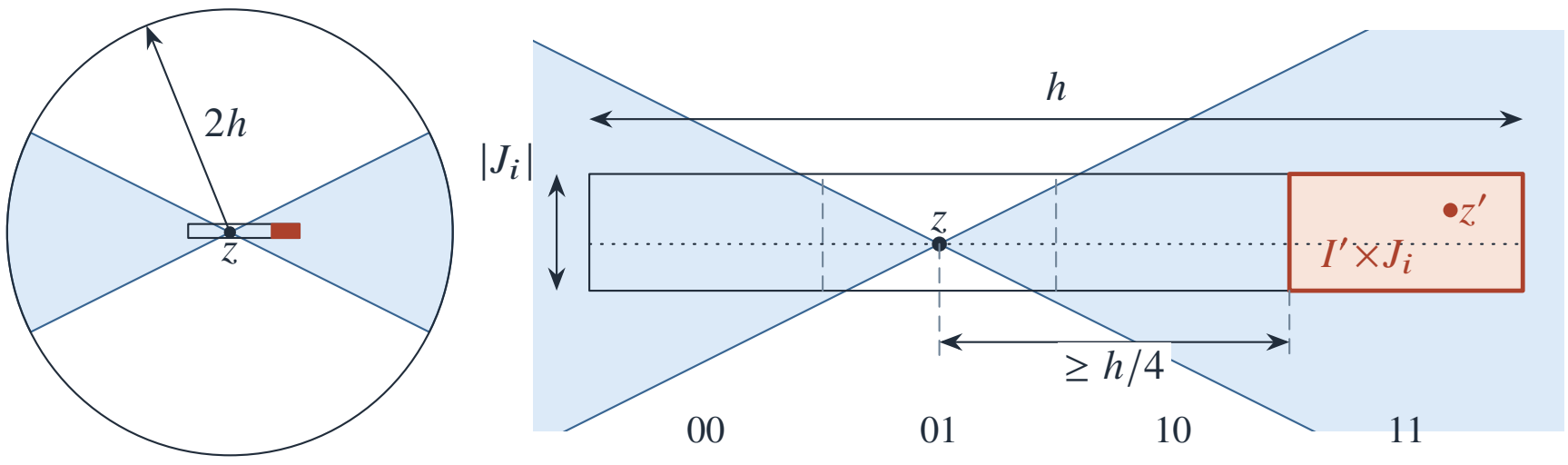
\legendline{fig:quarter}{The ball of radius $2h$ is shown on the left. The enlargement on the right illustrates the case of slope $1/2$.
The two digits below each subinterval specify that subinterval.
The shaded quarter at the far end lies in the sector and accounts for one fourth of the integral over the whole rectangle.}
\end{artwork}

For $z'=(u',v')\in I'\times J_i$, we have
\begin{align*}
 \frac h4\le|u-u'|\le h,\qquad
 |v-v'|\le h2^{-j_i}/4\le 2^{-j_i}|u-u'|.
\end{align*}
This verifies the cone condition in the plane. For $n\ge3$, we further restrict the displacement $\eta$ in the last $n-2$ coordinates
by requiring $|\eta|<h2^{-j_i}/4$. Since $\xi\in U_\ell$, we have $\xi-\eta\in[0,1)^{n-2}$ and
\begin{align*}
 |(v-v',\eta)|\le \sqrt2\,h2^{-j_i}/4\le 2^{1-j_i}|u-u'|.
\end{align*}
In either case, the change of variables $y=(u-u',v-v',\eta)$ has Jacobian of absolute value one,
and $|y|\le h\sqrt{1+2/16}<2h$. Restricting the integral to the region just described
and using~\eqref{caps} and~\eqref{quarter}, we obtain
\begin{align*}
 (A_{2h}^{C_{j_i}}\widetilde F)(x)
 &\ge\frac{2^{(n-1)j_i}}{(2h)^n}
       \frac{h^2 2^{-j_i}}{16}
       \,v_{n-2}\left(\frac{h2^{-j_i}}4\right)^{n-2} H_i(\ell,z)\\
 &=2^{-3n}v_{n-2}H_i(\ell,z).\qedhere
\end{align*}
\end{proof}

\subsection{Choice of a common radius}
Suppose $\ell\ge b$ and $F$ satisfies the hypotheses of \lemref{lem:geom}. Since $U_b\subset U_\ell$, for each $\xi\in U_b$ we have
\begin{align}\label{reduce}
 (A_{2^{1-\ell}}^{\Theta_L}\widetilde F)(z,\xi)
 \ge \frac{\gamma_n}d\sum_{i=1}^d H_i(\ell,z).
\end{align}
We shall construct a function $F$ of integral one on $Q$ and choose, for each $z$, a depth $\ell(z)$ common to all $i$
so that the right-hand side exceeds $\gamma_n(L+7)/16$ outside a set of small measure.

Let $\D_0=[0,H)\cap\Z$. To each $A\in\D_0$ we associate a candidate depth and radius
\begin{align*}
 \ell_A=b+3A,\qquad r_A=2^{1-\ell_A}.
\end{align*}
Spacing the depths three digits apart leaves two unused digits after each candidate depth, as required by \lemref{lem:geom}.
Since $H=(L+1)^d$, we can specify $A$ by choosing its $d$ digits in base $L+1$ one at a time,
allowing leading zeros. Write
\begin{align*}
 w_i=(L+1)^{d-i}\quad(0\le i\le d),\qquad w_0=H,\quad w_d=1.
\end{align*}

Start with $a_0(z)=0$ and $\D_0(z)=\D_0$. Suppose we have completed the first $i-1$ steps, and put $a=a_{i-1}(z)$.
Partition $\D_{i-1}(z)=[a,a+w_{i-1})\cap\Z$ into $L+1$ equal intervals of integers,
\begin{align*}
 [a+tw_i,a+(t+1)w_i)\cap\Z,\qquad t=0,\ldots,L .
\end{align*}
Let $T_i(z)$ denote the index of the interval selected at step $i$ according to the rule given below. Set
\begin{align}\label{branch}
 a_i(z)=a_{i-1}(z)+T_i(z)w_i,\qquad
 \D_i(z)=[a_i(z),a_i(z)+w_i)\cap\Z .
\end{align}
The unique integer $a_d(z)$ left after step $d$ then satisfies
\begin{align*}
 a_d(z)=\sum_{i=1}^d T_i(z)w_i,\qquad
 \{a_d(z)\}=\D_d(z)\subset\cdots\subset\D_1(z)\subset\D_0 .
\end{align*}

\begin{artwork}
\begin{tikzpicture}[art,x=1cm,y=1cm]
  \foreach \i/\t/\a/\b/\c/\e in {1/2/0/27/54/81,2/0/54/63/72/81,3/2/54/57/60/63,4/1/60/61/62/63}{
   \begin{scope}[shift={(0,{1.08*(4-\i)})}]
     \node[anchor=east] at (-.43,.21) {$T_{\i}=\t$};
     \ifnum\i<4
       \path[fill=ice,draw=none] (3*\t,0)--(3*\t+3,0)--(9,-.66)--(0,-.66)--cycle;
       \draw[xx] (3*\t,0)--(0,-.66) (3*\t+3,0)--(9,-.66);
     \fi
     \path[draw=none,fill=water] (3*\t,0) rectangle (3*\t+3,.42);
     \draw[thin,steel] (0,0) rectangle (9,.42) (3,0)--(3,.42) (6,0)--(6,.42);
     \draw[steel,line width=.9pt] (3*\t,0) rectangle (3*\t+3,.42);
     \foreach \x/\val in {0/\a,3/\b,6/\c,9/\e}
        \node[above,smalltxt,fill=white,inner sep=1.35pt] at (\x,.445) {$\val$};
     \foreach \j in {0,1,2}{
        \ifnum\j=\t \node[steel] at ({3*\j+1.5},.21) {$\mathbf{\j}$};
        \else \node[gridgray] at ({3*\j+1.5},.21) {$\j$};\fi }
   \end{scope}
  }
  \fill[rust] (3,0)circle(1.6pt);
  \draw[thin,rust] (3,0)--(3,-.21)--(3.48,-.21) node[right,inner sep=1.4pt,rust] {$a_4=61$};
\end{tikzpicture}
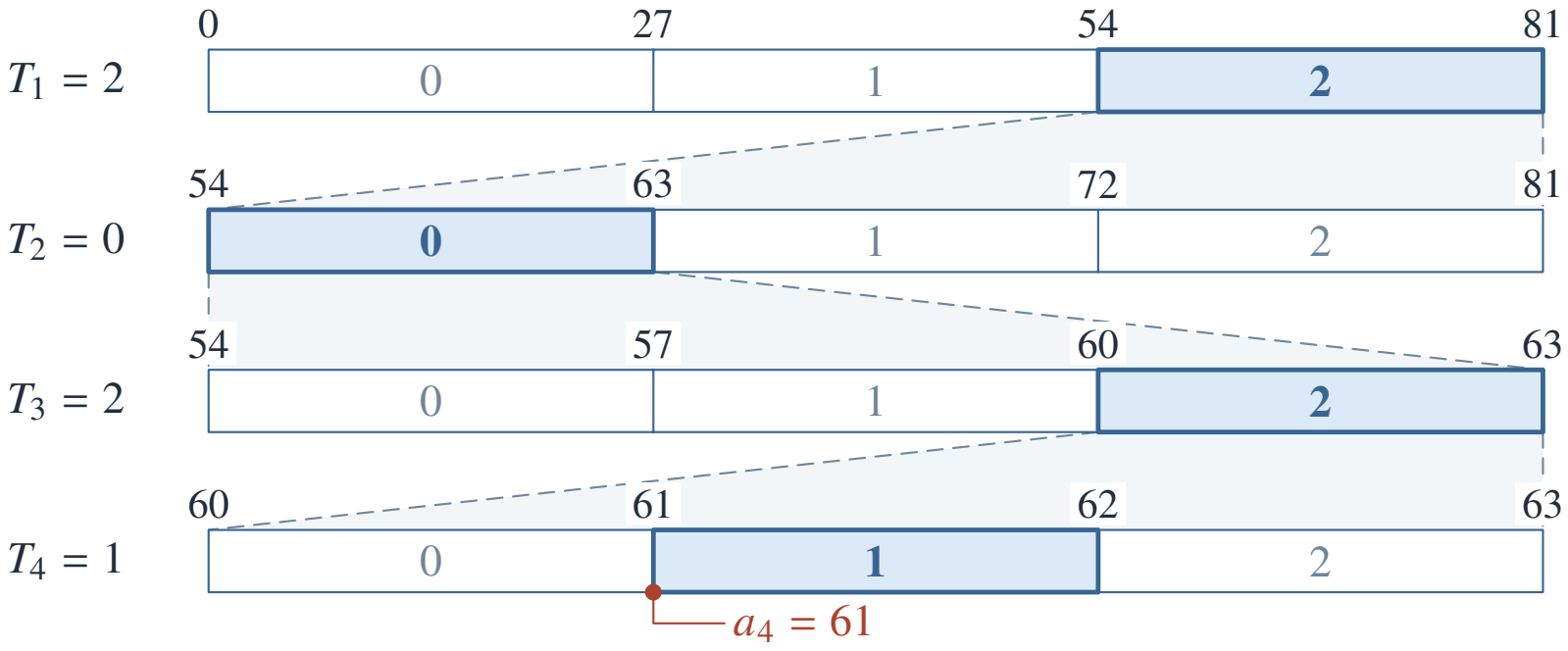
\legendline{fig:selection}{The case $L=2$.
The blue interval in each row is enlarged in the next row.
The successive choices $(2,0,2,1)$ leave the single integer $2\cdot27+0\cdot9+2\cdot3+1=61$.
All intervals contain their left endpoints and exclude their right endpoints.}
\end{artwork}

Thus $T_i(z)$ is the $i$th digit of $a_d(z)$ in base $L+1$.
To determine this digit, we compare several pairs of binary digits of $u$ and $v$.
Each set of comparisons determines both an index $T_i(z)$ and a nonnegative factor $W_i(z)$.
The product of these factors will be our function $F(z)$.

We now describe the selection rule at step $i$. For $a=a_{i-1}(z)$ and $1\le q\le L$, set
\begin{align}\label{positions}
 \begin{aligned}
 p_{i,q}(a)&=b+3(a+qw_i),\\
 p'_{i,q}(a)&=b+k_i+3\bigl(a+(q+1)w_i\bigr).
 \end{aligned}
\end{align}
These are positions in the binary expansions of $u$ and $v$, respectively. Denote the corresponding digits by $X_{i,q}$ and $Y_{i,q}$ and introduce a marker digit $\beta_i$ by setting
\begin{align}\label{tests}
 X_{i,q}(z)=u_{p_{i,q}(a)},\qquad Y_{i,q}(z)=v_{p'_{i,q}(a)},\qquad
 \beta_i(z)=v_{m_i},\quad m_i=b+k_i+3H+1.
\end{align}
We shall omit the argument $z$ when there is no ambiguity. Let
\begin{align*}
 \M_i=\bigcap_{q=1}^{L}\{X_{i,q}=Y_{i,q}\},\qquad
 \tau_i=\min\bigl(\{1\le q\le L:X_{i,q}\ne Y_{i,q}\}\cup\{L\}\bigr).
\end{align*}
Thus $\M_i$ is the event that all $L$ pairs match, and $\tau_i$ is the index of the first mismatch,
with $\tau_i=L$ if all pairs match. In particular, $\tau_i=L$ requires only that the first $L-1$ pairs match. Set
\begin{align}\label{rule}
 (T_i,W_i)=
 \begin{cases}
 (0,\,2^L\chi_{\M_i}),&\beta_i=0,\\
 (\tau_i,\,1),&\beta_i=1.
 \end{cases}
\end{align}
If $\beta_i=0$, we retain the leftmost subinterval and assign a nonzero weight only on $\M_i$.
If $\beta_i=1$, we select the subinterval with index $\tau_i$ and give it weight one.
We update $a_i$ according to~\eqref{branch} and continue through step $d$ even when $W_i=0$. Finally, put
\begin{align}\label{product}
 F(z)=\prod_{i=1}^d W_i(z),\qquad \ell(z)=b+3a_d(z).
\end{align}
Only finitely many digits can occur in this construction, so $F$ and $\ell$ are measurable simple functions.

In~\eqref{positions}, the digit of $v$ corresponds to the subdivision point immediately to the right of the one used for the digit of $u$.
If $A\in\D_i(z)$ and $t=T_i(z)$, then $a+tw_i\le A<a+(t+1)w_i$. Hence
\begin{align}\label{cut}
 \begin{aligned}
 p_{i,q}(a)\le\ell_A&\quad\Longleftrightarrow\quad q\le t,\\
 p'_{i,q}(a)\le\ell_A+k_i&\quad\Longleftrightarrow\quad q+1\le t.
 \end{aligned}
 \qquad \ell_A+k_i<m_i .
\end{align}
The last inequality follows from $A\le H-1$. Recall that $I_\ell(u)$ fixes precisely the first $\ell$ digits of $u$.
Among the digits used at this step, $R_i(\ell_A,z)$ therefore fixes the first $t$ digits of $u$ and the first $(t-1)_+$ digits of $v$.
Here $s_+=\max\{s,0\}$.

\begin{artwork}
\begin{tikzpicture}[art,x=1.72cm,y=1cm]
 \draw[->,thin,gridgray] (.28,2.03)--(6.65,2.03);
 \foreach \q in {1,...,6}{
   \draw[gridgray,thin] (\q,1.96)--(\q,2.10);
   \node[above,inner sep=1.4pt] at (\q,2.10) {$\q$};}
 \node[anchor=east] at (.43,1.39) {$u$};
 \node[anchor=east] at (.43,.12) {$v$};
 \foreach \q in {1,...,5}{
    \ifnum\q<4 \draw[steel,semithick] (\q,1.15)--(\q+1,.36);
    \else \draw[xx] (\q,1.15)--(\q+1,.36);\fi
    \ifnum\q<5 \def\bg{water}\else\def\bg{white}\fi
    \path[draw=steel,fill=\bg] (\q-.34,1.15) rectangle (\q+.34,1.63);
    \node at (\q,1.39) {$X_{i,\q}$};
    \ifnum\q<4 \def\bg{water}\else\def\bg{white}\fi
    \path[draw=steel,fill=\bg] (\q+.66,-.12) rectangle (\q+1.34,.36);
    \node at (\q+1,.12) {$Y_{i,\q}$};
 }
 \draw[rust,densely dashed,semithick] (4.5,2.33)--(4.5,-.3);
 \node[rust,anchor=north,inner sep=1pt] at (4.5,-.3) {$(A-a)/w_i$};
\end{tikzpicture}
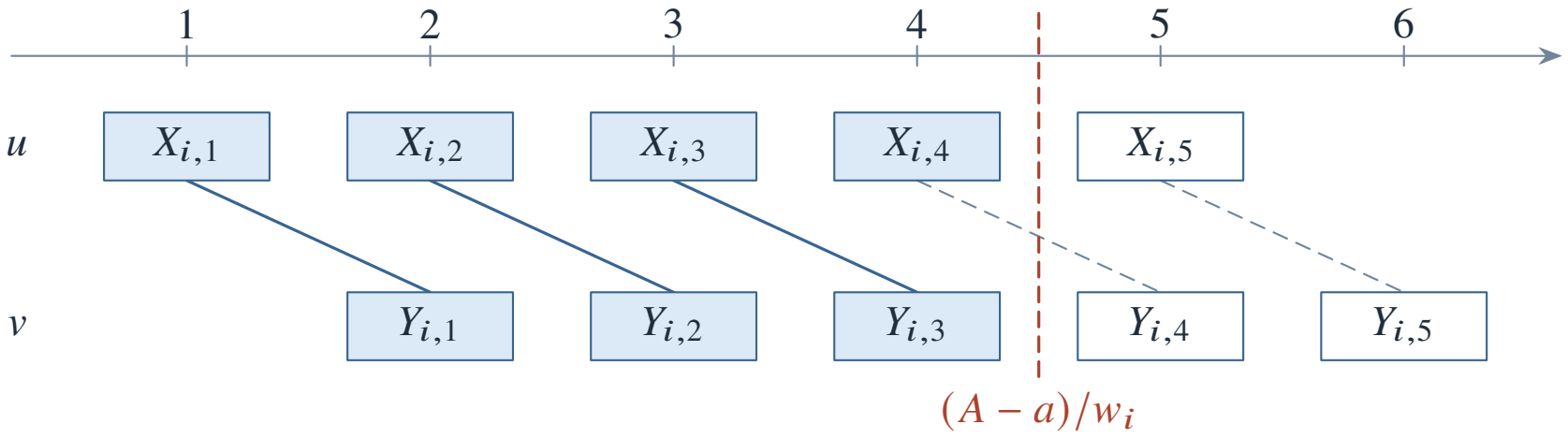
\legendline{fig:shift}{The case $L=5$, $t=4$.
The scale in the top row is $(p-b)/(3w_i)-a/w_i$. In the bottom row, $p$ is replaced by $p-k_i$.
Blue indicates a fixed digit.
Only the first three pairs are completely fixed. In the fourth pair, $X_{i,4}$ is fixed while $Y_{i,4}$ is free.}
\end{artwork}

\subsection{Independence of the digits and distribution of the indices}
We equip $Q$ with area measure and denote the corresponding probability and expectation by $\Prob$ and $\E$, respectively.
Prescribing the values of any $N$ distinct digits in the binary expansions of $u$ and $v$ gives a set of area $2^{-N}$.
Indeed, subdivide the two coordinate intervals to depths $p$ and $q$, respectively, large enough to include all the prescribed positions.
Of the $2^{p+q}$ rectangles of equal area so obtained, exactly $2^{p+q-N}$ meet the prescribed conditions.
Thus the digits are mutually independent, each taking the values zero and one with equal probability.

At the beginning of step $i$, every possible left endpoint has the form $a=mw_{i-1}$,
where $m$ is an integer with $0\le m<(L+1)^{i-1}$. Let $\G_0=\{\varnothing,Q\}$ and, for $1\le i\le d$, let
\begin{align*}
 \G_i=\sigma\bigl(\G_{i-1},\,u_{p_{i,q}(a)},\,v_{p'_{i,q}(a)},\,v_{m_i}
        :a=mw_{i-1},\ 0\le m<(L+1)^{i-1},\ 1\le q\le L\bigr).
\end{align*}
Thus $\G_i$ is generated by all the binary digits that can occur in the first $i$ steps.
Given $\G_{i-1}$, the left endpoint $a_{i-1}$ and the digit positions for step $i$ are determined.

\begin{lemma}\label{lem:law}
The random variables $T_1,\ldots,T_d$ defined by~\eqref{branch}--\eqref{rule}
are mutually independent and have the common distribution
\begin{align}\label{law}
 \Prob(T_i=t)=
 \begin{cases}
  1/2,&t=0,\\
  2^{-t-1},&1\le t<L,\\
  2^{-L},&t=L.
 \end{cases}
\end{align}
Moreover, $\E[W_i\mid\G_{i-1}]=1$ and consequently $\int_Q F=1$.
For every $A\in\D_0$, the function $F$ uses neither $u_{\ell_A+1}$ nor $u_{\ell_A+2}$.
\end{lemma}

\begin{proof}
We first verify that different steps use disjoint sets of binary digits. For $a=mw_{i-1}$, we have
\begin{align*}
 \frac{p_{i,q}(a)-b}{3}=w_i\big((L+1)m+q\big),\qquad 1\le q\le L .
\end{align*}
This integer is divisible by $w_i$ but not by $w_{i-1}$, which determines $i$ uniquely.
Dividing by $w_i$ and then taking the quotient and remainder modulo $L+1$ gives $m$ and $q$, respectively. Moreover, all digit positions in the first coordinate are congruent to $b$ modulo three.
Thus $F$ uses neither of the two digits specified in the lemma.

For a fixed left endpoint, the digit positions in the second coordinate increase strictly with $q$. Since $a+(L+1)w_i\le H$ and
$k_{i+1}-k_i=6H$, we have
\begin{align}\label{bands}
 b+k_i<p'_{i,q}(a)\le m_i-1,\qquad
 m_i=b+k_i+3H+1<b+k_{i+1}\quad(i<d).
\end{align}
Hence the sets of positions in the second coordinate used at different steps are also disjoint, even when the marker digits are included.

It follows that, conditional on $\G_{i-1}$, the $2L+1$ digits used at this step are still mutually independent and each takes the values zero and one with equal probability.
Each pair matches with probability $1/2$, so $\Prob(\M_i\mid\G_{i-1})=2^{-L}$.
The marker digit $\beta_i$ is independent of all these pairs. By~\eqref{rule},
\begin{align*}
 \E[W_i\mid\G_{i-1}]=\tfrac12\,2^L2^{-L}+\tfrac12=1 .
\end{align*}
Taking successive conditional expectations, starting with $W_d$, gives $\int_Q F=1$.
If $\beta_i=0$, then $T_i=0$. If $\beta_i=1$, the choice $T_i=t$ for $1\le t<L$ occurs precisely when
the first $t-1$ pairs match and the $t$th pair does not. The choice $T_i=L$ requires only that the first $L-1$ pairs match.
Thus, given $\G_{i-1}$, the probabilities of $T_i=t$ for $1\le t<L$ and of $T_i=L$ are, respectively,
\begin{align*}
 \tfrac12\cdot2^{-(t-1)}\cdot\tfrac12=2^{-t-1},\qquad
 \tfrac12\cdot2^{-(L-1)}=2^{-L}.
\end{align*}
This gives the conditional distribution in~\eqref{law}. Since $T_1,\ldots,T_{i-1}$ are $\G_{i-1}$-measurable
and this distribution is independent of all earlier choices, $T_1,\ldots,T_d$ are mutually independent.
\end{proof}

\subsection{Rectangular averages at a common depth}
We now compute $H_i$. By step $i$ we have determined only the first $i$ digits of $a_d(z)$.
The following lemma shows that these digits already determine the average over the $i$th rectangle.

\begin{lemma}\label{lem:identity}
Let $F$ be given by~\eqref{product}. For every $z\in Q$, every $1\le i\le d$,
and every $A\in\D_i(z)$, we have
\begin{align}\label{identity}
 H_i(\ell_A,z)=\frac{1+2^{(T_i(z)-1)_+}}2 .
\end{align}
In particular, taking $A=a_d(z)$, we obtain~\eqref{identity} at the same depth $\ell(z)$
for all $1\le i\le d$ simultaneously.
\end{lemma}

\begin{proof}
Fix $z=(u,v)$, $i$, and $A\in\D_i(z)$. Write $\ell=\ell_A$ and $R=R_i(\ell,z)$.
Let $\Prob_R$ and $\E_R$ denote probability and expectation with respect to normalized area measure on $R$, so that
\begin{align*}
 \Prob_R(B)=\frac{|B\cap R|}{|R|},\qquad
 \E_R g=\frac1{|R|}\int_R g(z')\dd z' .
\end{align*}
By the definition of dyadic intervals, $z'=(u',v')\in R$ if and only if
\begin{align}\label{prefix}
 u'_p=u_p\quad(1\le p\le\ell),\qquad
 v'_p=v_p\quad(1\le p\le\ell+k_i).
\end{align}
The condition $A\in\D_i(z)$ refers to the fixed point $z$. In computing $\E_R F$, we let $z'$ range over the whole of $R$,
with each $z'$ following its own path according to~\eqref{rule}.
In particular, we cannot assume that $T_i(z')=T_i(z)$.

We use the same notation $\G_h$ for the restriction of this $\sigma$-algebra to $R$. Conditioning on $\G_h$ amounts to prescribing,
in addition to~\eqref{prefix}, all the binary digits that can occur in the first $h$ steps.
More precisely, if $B$ is a nonempty subset of $R$ obtained by prescribing all these digits, then
\begin{align*}
 \E_R[g\mid\G_h](z')=\frac{1}{|B|}\int_B g(w)\dd w\qquad(z'\in B).
\end{align*}
By the counting argument preceding \lemref{lem:law}, all remaining digits are still mutually independent on $B$, each taking the values zero and one with equal probability.

\begin{artwork}
\begin{tikzpicture}[art,x=1cm,y=1cm]
 \draw[thin,->,gridgray] (-.52,0)--(11.84,0) node[right,inner sep=1pt] {$p$};
 \fill[water] (0,-.17) rectangle (2.3,.17);
 \fill[water] (4.5,-.17) rectangle (5.93,.17);
 \foreach \h/\a in {{i-1}/0,i/4.5,{i+1}/9}{
   \begin{scope}[shift={(\a,0)}]
    \draw[steel,thin] (0,-.17) rectangle (2.3,.17);
    \draw[steel,thin] (0,-.17)--(0,-.28);
    \node[below,inner sep=1pt] at (0,-.28) {$b+k_{\h}$};
    \fill[steel] (2.3,0)circle(1.5pt);
    \node[below,inner sep=1pt] at (2.3,-.28) {$m_{\h}$};
   \end{scope}
 }
 \draw[rust,densely dashed,thick] (5.93,-.36)--(5.93,.39);
 \node[above,rust,inner sep=1pt] at (5.93,.39) {$\ell+k_i$};
 \node[steel] at (1.15,.51) {All fixed};
 \node[steel] at (10.15,.51) {All free};
\end{tikzpicture}
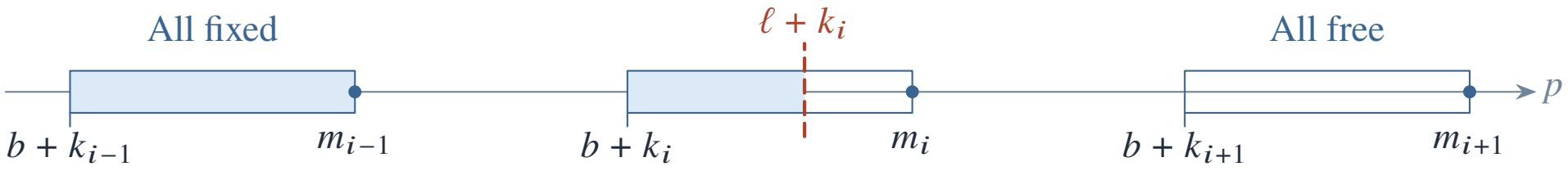
\legendline{fig:bands}{Digit positions in the second coordinate for three consecutive steps. All digits to the left of the red line are fixed. The dots indicate the positions $m_h$ of the marker digits. The marker $\beta_i$ and all subsequent markers lie to the right of the line.}
\end{artwork}

We first prove by induction that for every $h<i$ and every $z'\in R$,
\begin{align}\label{path}
 T_h(z')=T_h(z),\qquad a_h(z')=a_h(z).
\end{align}
Initially $a_0(z')=a_0(z)=0$. If $a_{h-1}(z')=a_{h-1}(z)$, then the two points use the same digit positions
at step $h$. By~\eqref{bands}, $m_h<b+k_i\le\ell+k_i$, so all digits of the second coordinate used at this step, including the marker,
are fixed. If $\beta_h(z)=0$, both points select the index zero.

Suppose that $\beta_h(z)=1$ and put $t_h=T_h(z)$.
Since $A\in\D_i(z)\subset\D_h(z)$, it follows from~\eqref{cut} that the first $t_h$ digits of $u$ used at this step are also fixed.
When $t_h<L$, the first $t_h-1$ pairs still match at $z'$ and the pair with index $t_h$ still fails to match.
When $t_h=L$, agreement of the first $L-1$ pairs suffices to ensure that the index $L$ is selected.
Thus $T_h(z')=T_h(z)$, and~\eqref{branch} gives~\eqref{path}.

By~\eqref{path}, all points of $R$ select the same intervals in the first $i-1$ steps, although the corresponding factors $W_h$ may vary on $R$.
Fix $h<i$. If $\beta_h=1$, then $W_h=1$. If $\beta_h=0$, then $T_h=0$,
and~\eqref{cut} shows that all $L$ digits of the first coordinate used at this step lie beyond position $\ell$.
None of these digits occurs in the first $h-1$ steps. Conditional on $\G_{h-1}$,
the probability that they all match the prescribed digits in the second coordinate is still $2^{-L}$. Hence
\begin{align}\label{before}
 \E_R[W_h\mid\G_{h-1}]=1\qquad(h<i).
\end{align}

We turn to step $i$. Write $t=T_i(z)$ and $s=(t-1)_+$. By~\eqref{path},
all points of $R$ start this step with the same left endpoint. By~\eqref{cut}, precisely the first $s$ pairs are completely fixed.
If $t=0,1$, then $s=0$. If $2\le t\le L$, then $\tau_i(z)=t$,
so the first $t-1$ pairs match at $z$ and hence throughout $R$.
Even when $t=L$, both the last digit of $v$ used in the pairs and the marker $\beta_i(z')$ remain free.

Given $\G_{i-1}$, fix also all the digits of the first coordinate used at this step.
The remaining $L-s$ digits of the second coordinate and $\beta_i$ are still mutually independent, each taking the values zero and one with equal probability.
Of the $2^{L-s}$ possible choices for these $L-s$ digits, exactly one makes all the pairs match.
This count is independent of the values just fixed in the first coordinate. Taking account of $\beta_i$, we obtain
\begin{align*}
 \Prob_R\bigl(\M_i\cap\{\beta_i=0\}\mid\G_{i-1}\bigr)
   =\tfrac12\,2^{-(L-s)} .
\end{align*}
Thus, by~\eqref{rule},
\begin{align}\label{now}
 \E_R[W_i\mid\G_{i-1}]
   =\frac12\,2^L\,2^{-(L-s)}+\frac12=\frac{1+2^s}{2}.
\end{align}

\begin{artwork}
\begin{tikzpicture}[art,x=1cm,y=1cm]
 \foreach \q/\lab in {0/{(1,1)},1/{(1,0)},2/{(0,1)},3/{(0,0)}}{
   \node at (2*\q+1,1.42) {$\lab$};
   \path[draw=steel,fill=water] (2*\q,0) rectangle (2*\q+2,.57);
   \node at (2*\q+1,.285) {$1$};
   \ifnum\q=0
    \path[draw=rust,fill=apricot] (0,.57) rectangle (2,1.14);
    \node[rust] at (1,.855) {$32$};
   \else
    \path[draw=steel,fill=ice] (2*\q,.57) rectangle (2*\q+2,1.14);
    \node at (2*\q+1,.855) {$0$};
   \fi
 }
 \node[anchor=east] at (-.18,1.42) {Matches};
 \node[anchor=east] at (-.18,.855) {$\beta_i(z')=0$};
 \node[anchor=east] at (-.18,.285) {$\beta_i(z')=1$};
 \draw[rust] (0,.57) rectangle (2,1.14);
\end{tikzpicture}
\legendline{fig:mean}{The example in \Fig{fig:shift}, continued.
After fixing the digits of the first coordinate, we record whether pairs $4$ and $5$ match. The two entries in each column heading correspond to these pairs in order, with $1$ denoting a match.
The eight cells are equally likely and give the values of $W_i(z')$. Their average is $(32+4)/8=9/2$.}
\end{artwork}

Finally, let $h>i$. Different points may now select different intervals.
Given $\G_{h-1}$, the left endpoint for step $h$ is determined.
By~\eqref{bands}, $\ell+k_i<m_i<b+k_h$, so all digits of the second coordinate used at this step, including the marker, are free.
Whatever the values of the digits in the first coordinate, the probability that all pairs match is $2^{-L}$. Hence
\begin{align}\label{after}
 \E_R[W_h\mid\G_{h-1}]=\tfrac12\,2^L2^{-L}+\tfrac12=1\qquad(h>i).
\end{align}

Let $P_0=1$ and $P_h=\prod_{q=1}^h W_q$. Since $P_{h-1}$ is $\G_{h-1}$-measurable,
\begin{align*}
 \E_R P_h=\E_R\!\left[P_{h-1}\E_R(W_h\mid\G_{h-1})\right].
\end{align*}
Applying~\eqref{after}, \eqref{now}, and~\eqref{before} in succession, we obtain
\begin{align*}
 H_i(\ell_A,z)=\E_R P_d=\E_R P_i
     =\frac{1+2^s}{2}\,\E_R P_{i-1}=\frac{1+2^s}{2}.
\end{align*}
Since $a_d(z)\in\D_i(z)$ for every $i$, we may take $A=a_d(z)$ for all $i$ simultaneously.
\end{proof}

We illustrate the computation in \lemref{lem:identity} with the four choices in \Fig{fig:selection}.
Take $n=2$, $L=2$, and $b=0$. Then $d=4$, $H=81$, and
\begin{align*}
 (w_1,w_2,w_3,w_4)=(27,9,3,1),\qquad
 (k_1,k_2,k_3,k_4)=(2,488,974,1460).
\end{align*}
Choose $z=(u,v)$ with
\begin{align*}
 u=0,\qquad v=2^{-246}+2^{-1218}+2^{-1646}+2^{-1704}.
\end{align*}
By~\eqref{tests}, $m_i=k_i+244$, so the four marker digits are $(1,0,1,1)$.
At the first step, $u_{81}=v_{164}=0$, so $\tau_1=2$ and $a_1=2\cdot27=54$.
The second marker digit is zero, so $a_2=a_1=54$.
At the third step, \eqref{positions} gives
\begin{align*}
 p_{3,1}(54)=3(54+3)=171,\qquad
 p'_{3,1}(54)=974+3(54+6)=1154.
\end{align*}
Since $u_{171}=v_{1154}=0$, we have $T_3=2$ and hence $a_3=54+2\cdot3=60$.
At the fourth step, the very first pair fails to match since $u_{183}=0$ and $v_{1646}=1$. Thus
\begin{align*}
 (T_1,T_2,T_3,T_4)=(2,0,2,1),\qquad a_4=60+1=61.
\end{align*}
The common depth is $\ell=3\cdot61=183$. At this depth the third rectangle is
\begin{align*}
 R=R_3(183,z)=I_{183}(u)\times I_{1157}(v).
\end{align*}

\begin{artwork}
\begin{tikzpicture}[art,x=1.52cm,y=.515cm]
 \foreach \j/\title in {0/i,1/a_{i-1},2/{p_{i,1}},3/{p_{i,2}},4/{p'_{i,1}},5/{p'_{i,2}},6/m_i,7/\ell+k_i}
     \node at (\j,4.65) {$\title$};
 \foreach \i/\a/\p/\q/\s/\t/\m/\k in {1/0/81/162/164/245/246/185,2/54/189/216/704/731/732/671,3/54/171/180/1154/1163/1218/1157,4/60/183/186/1646/1649/1704/1643}{
  \begin{scope}[shift={(0,{4-\i+.5})}]
   \node at (0,0) {$\i$};
   \node at (1,0) {$\a$};
   \foreach \col/\val/\lim in {2/\p/183,3/\q/183,4/\s/1157,5/\t/1157,6/\m/1157}{
     \ifnum\val>\lim \def\bg{white}\else\def\bg{water}\fi
     \path[draw=steel,thin,fill=\bg] (\col-.416,-.37)rectangle(\col+.416,.37);
     \node at (\col,0) {$\val$};
   }
   \ifnum\i=3 \node[rust] at (7,0) {$\k$};\else\node at (7,0) {$\k$};\fi
  \end{scope}
 }
 \draw[thin,ink] (-.34,4.1)--(7.4,4.1) (-.34,-.12)--(7.4,-.12);
\end{tikzpicture}
\legendline{fig:four}{Digit positions along the path of $z$.
The blue cells indicate the digits fixed by the third rectangle, up to positions $183$ and $1157$ in the first and second coordinates, respectively.
Other points in the rectangle may use different digit positions at the fourth step.}
\end{artwork}

We compute the average of $F$ over $R$ directly. The first marker digit is fixed at one, so $W_1=1$.
The second marker digit is fixed at zero, but $u'_{189}$ and $u'_{216}$ are free.
Exactly one of the four choices matches $(v'_{704},v'_{731})=(0,0)$.
Thus the average of $W_2$ is $4/4=1$.

At the third step, $u'_{171}=v'_{1154}=0$ and $u'_{180}=0$, while $v'_{1163}$ and $v'_{1218}$
are free. For $(v'_{1218},v'_{1163})=(0,0),(0,1),(1,0),(1,1)$,
the corresponding values of $W_3$ are $4,0,1,1$, independently of the two digits at the second step.
At the fourth step the conditional expectation is one along every path. Consequently,
\begin{align*}
 H_3(183,z)=1\cdot1\cdot\frac{4+0+1+1}{4}\cdot1=\frac32 .
\end{align*}
By~\eqref{identity}, the four rectangular averages are $(3/2,1,3/2,1)$, respectively.
At the common radius $r=2^{-182}$, \eqref{reduce} yields
\begin{align*}
 (A_{2^{-182}}^{\Theta_2}F)(z)\ge \frac1{64}\cdot
   \frac{3/2+1+3/2+1}{4}=\frac5{256}.
\end{align*}

\subsection{From the finite construction to almost everywhere divergence}
By \lemref{lem:identity}, we can compute all the rectangular averages at a common depth.
We now use the distribution in \lemref{lem:law} to estimate their sum.

\begin{lemma}\label{lem:finite}
For integers $L\ge1$ and $b\ge0$, let $\Theta_L$, $F$, and $\ell$ be as constructed above.
Then $\int_Q F=1$, and there exists a measurable set $E\subset Q$ such that
\begin{align}\label{target}
 |E|\le\frac{32}{(L+7)^2}.
\end{align}
For every $z\in Q\setminus E$ and $\xi\in U_b$, the radius $r=2^{1-\ell(z)}$ satisfies
\begin{align}\label{finite}
 r\in2^{\Z},\qquad r\le2^{1-b},\qquad
 (A_r^{\Theta_L}\widetilde F)(z,\xi)>\gamma_n\,\frac{L+7}{16}.
\end{align}
\end{lemma}

\begin{proof}
By \lemref{lem:law}, $\int_Q F=1$. Set
\begin{align*}
 Z_i=2^{(T_i-1)_+},\qquad V_i=\frac{1+Z_i}{2},
 \qquad V=\frac1d\sum_{i=1}^d V_i .
\end{align*}
By \lemref{lem:identity}, $H_i(\ell(z),z)=V_i(z)$.
Although all the rectangles have the same depth determined by $z$, each $V_i$ depends only on $T_i$.
Thus \lemref{lem:law} implies that $V_1,\ldots,V_d$ are mutually independent.

Separating the cases $t=0$, $1\le t<L$, and $t=L$ in~\eqref{law}, we obtain
\begin{align}\label{mom}
 \begin{aligned}
 \E Z_i &=\frac12+\sum_{t=1}^{L-1}2^{t-1}2^{-t-1}+2^{L-1}2^{-L}
          =\frac{L+3}{4},\\
 \E Z_i^2 &=\frac12+\sum_{t=1}^{L-1}2^{2t-2}2^{-t-1}+2^{2L-2}2^{-L}
          =\frac{3\cdot2^L+2}{8}.
 \end{aligned}
\end{align}
The sums in the middle of the first and second lines equal $(L-1)/4$ and $(2^L-2)/8$, respectively.
Thus the first moment grows linearly in $L$, while the second moment is of order $2^L$. This explains our choice of $d=2^L$.
Indeed,
\begin{align*}
 \E V=\frac{L+7}{8},\qquad
 \Var(V)=\frac{1}{4d^2}\sum_{i=1}^d\Var(Z_i)
  \le\frac{3\cdot 2^L+2}{32d}\le\frac18 .
\end{align*}
Let $E=\{z\in Q:V(z)\le (L+7)/16\}$. By Chebyshev's inequality,
\begin{align*}
 |E|\le\Prob\!\left(|V-\E V|\ge\tfrac12\E V\right)
 \le\frac{4\Var(V)}{(\E V)^2}\le\frac{32}{(L+7)^2}.
\end{align*}
For $z\in Q\setminus E$, we have $r\le2^{1-b}$ since $\ell(z)=b+3a_d(z)\ge b$.
By \lemref{lem:law}, $F$ does not use the digits at positions $\ell(z)+1$ and $\ell(z)+2$ in the first coordinate.
Thus, for $\xi\in U_b$, it follows from~\eqref{reduce} that
\begin{align*}
 (A_r^{\Theta_L}\widetilde F)(z,\xi)
   &\ge\frac{\gamma_n}d\sum_{i=1}^d H_i(\ell(z),z)
    =\gamma_n V(z)>\gamma_n\,\frac{L+7}{16}.\qedhere
\end{align*}
\end{proof}

\begin{proof}[Proof of \thmref{thm:negative}]
In \lemref{lem:finite}, increasing $L$ improves the lower bound for the average and decreases the upper bound for the measure of the exceptional set.
By increasing $b$ we can make all the candidate radii tend to zero uniformly.
To obtain a single kernel and a single input function, we multiply both the kernel and the function from the $m$th construction by
$2^{-m}$ and sum each series separately. The contribution of the $m$th kernel paired with the $m$th function therefore carries the factor
$2^{-2m}$. We choose $L_m$ so that $2^{-2m}L_m\to\infty$.

More precisely, for $m=1,2,\ldots$, take $L_m=2^{3m}$ and $b_m=m$. Let $F_m$, $\ell_m$, and $E_m$
denote the two functions and the exceptional set in \lemref{lem:finite}, respectively. Set
\begin{align}\label{series}
 \Omega_*=\sum_{m\ge1}2^{-m}\Theta_{L_m},\qquad
 \Omega=\frac{\Omega_*}{\norm{\Omega_*}},\qquad
 f=\sum_{m\ge1}2^{-m}\widetilde F_m .
\end{align}
By~\eqref{mass} and the monotone convergence theorem,
\begin{align*}
 \norm{\Omega_*}=\sum_{m\ge1}2^{-m}\|\Theta_{L_m}\|_1\asymp_n1,\qquad
 \norm{f}=\sum_{m\ge1}2^{-m}\int_Q F_m=1 .
\end{align*}
Hence $\norm{\Omega}=1$ and $f$ vanishes outside $Q_n$.
Since each $C_j$ is even, so is $\Omega$.
Both series are finite almost everywhere, and we may set their sums equal to zero wherever they are infinite.
For $\Omega$, we first make this change on the sphere and then extend the resulting function by homogeneity of degree zero.
By polar coordinates, the cone generated by a set of surface measure zero has Lebesgue measure zero in $\mathbb R^n$.
Since translations and reflections preserve null sets, these changes leave $A_r^\Omega f(x)$ unchanged for every $x\in\mathbb R^n$ and $r>0$.

Let $G_m=(Q\setminus E_m)\times U_m$. Allowing for the two boundary strips of width
$2^{-m}/4$ in each of the last $n-2$ coordinates, we obtain from~\eqref{target} that
\begin{align*}
 |Q_n\setminus G_m|\le |E_m|+1-|U_m|
 \le\frac{32}{(2^{3m}+7)^2}+(n-2)2^{-m-1}.
\end{align*}
The right-hand side is summable in $m$. By the Borel--Cantelli lemma, for almost every $x=(z,\xi)\in Q_n$,
we have $x\in G_m$ for all sufficiently large $m$.
For such an $x$, take $r_m=2^{1-\ell_m(z)}$. By~\eqref{finite},
$r_m\in2^{\Z}$ and $r_m\le2^{1-m}\to0$.
By nonnegativity, retaining only the $m$th term in each of the two series in~\eqref{series} gives
\begin{align*}
 (A_{r_m}^{\Omega} f)(x)
 &\ge\frac{2^{-2m}}{\norm{\Omega_*}}
     (A_{r_m}^{\Theta_{L_m}}\widetilde F_m)(x)\\
 &>\frac{\gamma_n\,2^{-2m}(2^{3m}+7)}{16\norm{\Omega_*}}
   \longrightarrow+\infty .
\end{align*}
This proves~\eqref{main}. Hence, for every $\lambda>0$,
\begin{align*}
 \lambda\,|\{x\in\R^n:(M_\Omega f)(x)>\lambda\}|
    \ge\lambda |Q_n|=\lambda .
\end{align*}
Letting $\lambda\to\infty$ and recalling that $\norm{f}=1$, we see that the weak type $(1,1)$ inequality fails.
Even if the inequality were assumed only for bounded functions of compact support, we could apply it to $f_N=\min\{f,N\}$.
Since $M_\Omega f_N\uparrow M_\Omega f$, letting $N\to\infty$ would yield the same contradiction.
\end{proof}

\begin{samepage}
\begin{remark}\label{rem:gap}
We examine the integrability of the kernel $\Omega$ in~\eqref{series}. Let $d_m=2^{L_m}$ and
$J_m=6(d_m-1)(L_m+1)^{d_m}$. By~\eqref{parameters}, $C_{J_m}$ corresponds to
the narrowest pair of caps in $\Theta_{L_m}$. Set $B_m=\{\theta\in\mathbb S^{n-1}:C_{J_m}(\theta)>0\}$.
By~\eqref{caps}, \eqref{mass}, and~\eqref{series},
\begin{align*}
 \sigma(B_m)\asymp_n 2^{-(n-1)J_m},\qquad
 \Omega(\theta)\ge \frac{2^{-m}2^{(n-1)J_m}}{d_m\|\Omega_*\|_1}
 \quad\text{for a.e. } \theta\in B_m .
\end{align*}
Since $\log J_m\ge d_m\log(L_m+1)$ and $\log(2^m d_m)=(m+L_m)\log 2$,
we have $\log(2+\Omega)\gtrsim_n J_m$ almost everywhere on $B_m$ for all sufficiently large $m$.
Consequently, for every fixed $\alpha>0$,
\begin{align*}
 \int_{\mathbb S^{n-1}}\Omega(\theta)\big(\log(2+\Omega(\theta))\big)^\alpha\,d\sigma(\theta)
 \gtrsim_{n,\alpha} \frac{2^{-m}J_m^\alpha}{d_m}
 \longrightarrow\infty\qquad(m\to\infty).
\end{align*}
This counterexample shows that the assumption $\Omega\in L^1(\mathbb S^{n-1})$ alone does not suffice for $M_\Omega$ to be of weak type $(1,1)$.
It does not settle whether $\Omega\in L(\log^+L)^\alpha(\mathbb S^1)$ is sufficient in the plane
for $0<\alpha<1/2$.
\end{remark}
\end{samepage}

\section{Proof of the weak type estimate in the plane}\label{sec:weak}

We now prove \thmref{thm:main}, beginning with \eqref{od}.
Since $M_\Omega f=M_{|\Omega|}|f|$, we may assume that $\Omega\ge0$ and $f\ge0$. Write
\begin{align*}
 C_\Omega=1+\|\Omega\|_{L(\log^+L)^{1/2}}.
\end{align*}
Since $\log(2+\Omega)\ge\log2$, we have $\|\Omega\|_1\lesssim C_\Omega$.

\subsection{The Calder\'on--Zygmund decomposition and the splitting of scales}
Choose a nonnegative radial function $\eta\in C_c^\infty(\mathbb R^2)$ equal to $1$ on $\{1\le|x|\le2\}$
and supported in $\{1/2<|x|<4\}$. Set
\begin{align*}
 K_j(x)=\eta(2^{-j}x)\,2^{-2j}\Omega(x/|x|),\qquad j\in\mathbb Z .
\end{align*}
If $2^k\le r<2^{k+1}$, decomposing the integral over $\{|y|<r\}$ into dyadic annuli gives
\begin{align*}
 r^{-2}\int_{|y|<r} f(x-y)\Omega(y)\,dy
 \le\sum_{j\le k}2^{2(j-k)}K_j*f(x)\le\frac43\sup_j |K_j*f(x)|.
\end{align*}
Thus, for $f\in L^1(\mathbb R^2)$ and $\lambda>0$, it suffices to prove that
\begin{align*}
 \big|\{x:\sup_j |K_j*f(x)|>C_\Omega\lambda\}\big|\lesssim\lambda^{-1}\|f\|_1 .
\end{align*}

Letting $P$ range over all cubes in $\mathbb R^2$ with sides parallel to the coordinate axes, we write
\begin{align*}
 M_{\rm HL}f(x)=
 \sup_{P\ni x}
       \frac1{|P|}\int_P|f(y)|\,dy,\qquad
 O=\{x:M_{\rm HL}f(x)>\lambda\}.
\end{align*}

We use the standard Calder\'on--Zygmund decomposition based on a Whitney decomposition of $O$.
See Stein~\cite[Chapter~I, Sections~2--3, and Chapter~VI, Section~1]{Stein70} and
Beltran, Roos and Seeger~\cite[Section~4.4, (4.7) and the ensuing decomposition]{BRS}.
The uniform bound on the number of neighbors of each cube will be used in Section~\ref{subsec:cross} to estimate the cross terms.

\begin{lemma}[Whitney form of the Calder\'on--Zygmund decomposition]\label{lem:cz}
There is a family $\mathcal Q$ of pairwise disjoint half-open dyadic cubes such that $O=\bigcup_{Q\in\mathcal Q}Q$ and
\begin{align*}
 5\operatorname{diam}(Q)\le\operatorname{dist}(Q,O^c)\le12\operatorname{diam}(Q)
 \qquad(Q\in\mathcal Q).
\end{align*}
With $f_Q=|Q|^{-1}\int_Q f$, we have $f=g+b$, where
\begin{align*}
 g=f\chi_{O^c}+\sum_Q f_Q\chi_Q,\qquad
 b=\sum_Q b_Q,\qquad b_Q=(f-f_Q)\chi_Q .
\end{align*}
Moreover,
\begin{align}\tag{CZ}\label{eq:CZ}
 \begin{gathered}
 \operatorname{supp}b_Q\subset\overline Q,\qquad
 \int b_Q=0,\qquad \|b_Q\|_1\lesssim\lambda|Q|,\\
 \sum_Q|Q|=|O|\lesssim\frac{\|f\|_1}{\lambda},\qquad
 \sum_Q\|b_Q\|_1\le2\|f\|_1,\qquad
 \|g\|_1\le\|f\|_1,\quad \|g\|_\infty\lesssim\lambda,\\
 \sup_{Q\in\mathcal Q}\#\{Q'\in\mathcal Q:2Q'\cap2Q\ne\varnothing\}\lesssim1 .
 \end{gathered}
\end{align}
\end{lemma}

By the method of rotations and \eqref{eq:CZ},
\begin{align*}
 \big|\{x:\sup_j|K_j*g(x)|>C_\Omega\lambda/2\}\big|
 &\lesssim (C_\Omega\lambda)^{-2}\|\Omega\|_1^2\|g\|_2^2\\
 &\lesssim\lambda^{-2}\|g\|_\infty\|g\|_1\lesssim\lambda^{-1}\|f\|_1 .
\end{align*}
One can also use the pointwise bound $|K_j*g|\lesssim M_\Omega g$.
Set $R_0=2^{10}$, $Q^*=(64R_0)Q$ and $E=\bigcup_Q Q^*$. Then
$|E|\lesssim\lambda^{-1}\|f\|_1$. It remains to estimate the contribution of the bad functions on $E^c$.

For each $s\in\mathbb Z$, set
\begin{align*}
 B_s=\sum_{|Q|=2^{2s}} b_Q .
\end{align*}
By disjointness, $\sum_s\|B_s\|_1=\sum_Q\|b_Q\|_1=\|b\|_1$.
For $x\notin E$, the support condition on the kernel gives
\begin{align*}
 K_j*b(x)=\sum_{s>-3}K_j*B_{j-s}(x)=\sum_{s\ge12}K_j*B_{j-s}(x).
\end{align*}
Indeed, if $\ell(Q)=2^{j-s}$ and $s<12$, then for $y\in Q$ we have
$|x-y|\ge(32R_0-1/2)\ell(Q)>4\cdot2^j$, so that $K_j*b_Q(x)=0$.
The two extra scales allow us to pass from $K_j$ to the continuous family of annular kernels below.

\subsection{Estimates at a fixed relative scale}
Fix $s>-3$. Following Christ and Rubio de Francia~\cite{CR},
we first establish the estimates
\begin{align}\label{eq:christ1}
	\left\|\sup_j|K_j*B_{j-s}|\right\|_1
	\le C\|\Omega\|_1\|b\|_1,
\end{align}
and, for $\Omega\in L^\infty(S^1)$,
\begin{align}\label{eq:christ2}
	\left\|\sup_j|K_j*B_{j-s}|\right\|_2
	\le C2^{-\epsilon s}\|\Omega\|_\infty
	\lambda^{1/2}\|b\|_1^{1/2},
\end{align}
where $\epsilon>0$ is independent of $s$.

By Young's inequality,
\begin{align*}
 \left\|\sup_j|K_j*B_{j-s}|\right\|_1
	&\le \sum_j\|K_j*B_{j-s}\|_1\le C\|\Omega\|_1\sum_j\|B_{j-s}\|_1=C\|\Omega\|_1\|b\|_1.
\end{align*}
This proves \eqref{eq:christ1}.

To prove \eqref{eq:christ2}, we apply the single-scale estimate of
Christ and Rubio de Francia~\cite[(2.3)]{CR} in view of \eqref{eq:CZ}.
For some $\epsilon>0$, this gives
\begin{align}\label{eq:christ3}
 \|K_0*B_{-s}\|_2^2
 \le C2^{-2\epsilon s}\lambda
 \|\Omega\|_\infty^2\|B_{-s}\|_1.
\end{align}
By dilation, for every $j\in\mathbb Z$ we have
\begin{align*}
 \|K_j*B_{j-s}\|_2^2
 \le C2^{-2\epsilon s}\lambda
 \|\Omega\|_\infty^2\|B_{j-s}\|_1.
\end{align*}
Consequently,
\begin{align*}
 \left\|\sup_j|K_j*B_{j-s}|\right\|_2^2
 &\le \sum_j\|K_j*B_{j-s}\|_2^2\le C2^{-2\epsilon s}\lambda
 \|\Omega\|_\infty^2\sum_j\|B_{j-s}\|_1=C2^{-2\epsilon s}\lambda
 \|\Omega\|_\infty^2\|b\|_1.
\end{align*}
This proves \eqref{eq:christ2}.

\subsection{Decomposition of the kernel and the intermediate scales}
Set
\begin{align*}
 A_0=\{\theta\in S^1:|\Omega(\theta)|<1\},\qquad
 A_i=\{\theta\in S^1:2^{i-1}\le|\Omega(\theta)|<2^i\},\quad i>0 .
\end{align*}
Let $K_j^i$ be the kernel obtained by restricting $\Omega$ to $A_i$ in the definition of $K_j$, that is,
\begin{align*}
 K_j^i(x)=\eta(2^{-j}x)\,2^{-2j}(\Omega\chi_{A_i})(x/|x|).
\end{align*}
Choose a power of two $N$ such that $N\ge32$ and $N\epsilon>1$. On $\mathbb R^2\setminus E$ we have
\begin{align}\label{eq:split}
 \begin{aligned}
 \sup_j|K_j*b|
 &\le\sup_j\left|\sum_{i\ge0}\sum_{12\le s\le Ni}K_j^i*B_{j-s}\right|
   +\sum_{i\ge0}\sum_{\substack{s\ge12\\s>Ni}}\sup_j|K_j^i*B_{j-s}|\\
 &=:I+II .
 \end{aligned}
\end{align}
For each fixed $j$, the bound $\sum_{i,s}\|K_j^i*B_{j-s}\|_1
\lesssim\|\Omega\|_1\|b\|_1$ justifies this rearrangement. By \eqref{eq:christ2},
\begin{align*}
 \|II\|_2\le C\lambda^{1/2}\|b\|_1^{1/2}
             \sum_{i\ge0}\sum_{s>Ni}2^{-\epsilon s}2^i
 \lesssim\lambda^{1/2}\|b\|_1^{1/2} .
\end{align*}
Since $C_\Omega\ge1$, we obtain $|\{II>C_\Omega\lambda/4\}|\lesssim\lambda^{-1}\|b\|_1$.

Applying \eqref{eq:christ1} separately to the terms in $I$, as in~\cite{CR}, would give
\begin{align*}
 |\{I>C_\Omega\lambda/4\}|\lesssim
 (C_\Omega\lambda)^{-1}\|b\|_1\sum_{i\ge1}Ni\,2^i|A_i| .
\end{align*}
Our hypothesis, however, gives only $\sum_{i\ge1}\sqrt i\,2^i|A_i|\lesssim\|\Omega\|_{L(\log^+L)^{1/2}}$.
We therefore keep $j$ fixed throughout the first sum in \eqref{eq:split} and group the level sets with $2^k\le i<2^{k+1}$.
More precisely, for $k\ge0$ let
\begin{align*}
 E_k&=\bigcup_{2^k\le i<2^{k+1}}A_i,\qquad s_k=N2^{k+1},\\
 m_k&=\max\Big\{\frac{2}{C_\Omega}\int_{E_k}\Omega(\theta)\,d\sigma(\theta),\,2^{-k}\Big\},
 \qquad \Omega_k=\frac{\Omega\chi_{E_k}}{C_\Omega m_k}.
\end{align*}
The set $A_0$ contributes only to $II$, and $\Omega\chi_{\{\Omega\ge1\}}=C_\Omega\sum_{k\ge0}m_k\Omega_k$.
From now on we use $i$ in place of $k$ to index these groups. By the definitions and the choice $N\ge32$,
\begin{align}\label{eq:layers}
 \begin{aligned}
 \|\Omega_i\|_1&\le\tfrac12,\qquad \|\Omega_i\|_\infty\le 2^{i+2^{i+1}}\le2^{s_i/16},
       \qquad \sum_i s_i^{-1}=\frac1{2N}\sum_i2^{-i}=\frac1N,\\
 \sum_i m_i\sqrt{s_i}
 &\le\sqrt{2N}\sum_i2^{-i/2}+\frac{2\sqrt{2N}}{C_\Omega}
     \sum_i2^{i/2}\int_{E_i}\Omega(\theta)\,d\sigma(\theta)\\
 &\lesssim 1+\frac1{C_\Omega}\int_{S^1}\Omega\sqrt{\log(2+\Omega)}\,d\sigma\lesssim1 .
 \end{aligned}
\end{align}
In the last step we used the fact that $\log(2+\Omega)\gtrsim2^i$ on $E_i$.

Let $\mathcal H=L^2((0,\infty),dt/t)$. For $p=1,2$, write
$\|V\|_{L^p(\mathcal H)}=\|\|V(x,\cdot)\|_{\mathcal H}\|_{L^p_x}$.
For $t>0$ and a function $\xi$ on $S^1$, set
\begin{align*}
 I_j=[2^j,2^{j+1}),\qquad
 K_t^\xi(z)=\frac{\xi(z/|z|)}{t|z|}\chi_{[t,2t)}(|z|).
\end{align*}
When the superscript is a function, $K_t^\xi$ denotes this continuous family of annular kernels.
For $t\in I_j$, define
\begin{align}\label{eq:V}
 V(x,t)=\sum_{i\ge0}m_i\sum_{s=10}^{s_i}K_t^{\Omega_i}*B_{j-s}(x).
\end{align}
Denote by $V^+(x,t)$ the nonnegative function obtained by replacing each $b_Q$ by $|b_Q|$ in this expression.

\begin{lemma}\label{lem:middle}
For each fixed $c>0$, we have
\begin{align}\label{eq:middle-target}
 \big|\{x\notin E:\|V(x,\cdot)\|_{\mathcal H}>c\lambda\}\big|
 \lesssim_c\|f\|_1/\lambda .
\end{align}
The same estimate holds with $V$ replaced by $V^+$.
\end{lemma}

We begin the proof of \lemref{lem:middle} in Section~\ref{sec:middle}. We first show how the lemma yields the desired bound for $I$.
For $2^{j-1}<|z|<2^{j+2}$, we have
\begin{align*}
 \int_{2^{j-2}}^{2^{j+2}}\frac{\chi_{[t,2t)}(|z|)}{t|z|}\,\frac{dt}{t}
 =\frac1{|z|}\int_{|z|/2}^{|z|}\frac{dt}{t^2}
 =\frac1{|z|^2}\ge 2^{-2j-4}.
\end{align*}
Thus for each of the original level sets $A_l$,
\begin{align*}
 0\le K_j^l(z)\le C\sum_{\nu=-2}^1\int_{I_{j+\nu}}
                    K_t^{\Omega\chi_{A_l}}(z)\,\frac{dt}{t}.
\end{align*}
If $2^i\le l<2^{i+1}$ and $12\le s\le Nl$, then for $-2\le\nu\le1$,
\begin{align*}
 10\le s+\nu\le N(2^{i+1}-1)+1\le s_i,\qquad
 j-s=(j+\nu)-(s+\nu).
\end{align*}
We replace each $b_Q$ by $|b_Q|$, sum the nonnegative terms within each group and enlarge the range of summation. The Cauchy--Schwarz inequality then gives
\begin{align}\label{eq:bridge}
 \begin{aligned}
 I(x)&\le C C_\Omega\sup_j\sum_{\nu=-2}^1\int_{I_{j+\nu}}V^+(x,t)\,\frac{dt}{t}\le C C_\Omega\sqrt{4\log2}\,\|V^+(x,\cdot)\|_{\mathcal H}.
 \end{aligned}
\end{align}
By \lemref{lem:middle}, $|\{x\notin E:I(x)>C_\Omega\lambda/4\}|\lesssim\|f\|_1/\lambda$.
Combining this with the estimates for $II$, the good function and the exceptional set, we obtain
\begin{align*}
 \big|\{x:\sup_j|K_j*f(x)|>C_\Omega\lambda\}\big|\lesssim\lambda^{-1}\|f\|_1 .
\end{align*}
Since $M_\Omega f\le\tfrac43\sup_j|K_j*f|$, replacing $\lambda$ by $3\lambda/(4C_\Omega)$ yields \eqref{od}.

Finally, we prove \eqref{eq:hom}. If $\Omega\ne0$, we apply \eqref{od} to $\Omega/\|\Omega\|_1$ to obtain
\begin{align*}
 \|M_\Omega f\|_{1,\infty}
 &\le C\|\Omega\|_1\left(1+
 \left\|\frac{\Omega}{\|\Omega\|_1}\right\|_{L(\log^+L)^{1/2}}\right)\|f\|_1\\
 &= C\big(\|\Omega\|_1+A(\Omega)\big)\|f\|_1
 \lesssim A(\Omega)\|f\|_1 ,
\end{align*}
where we used $A(\Omega)\ge\sqrt{\log2}\,\|\Omega\|_1$ in the last step. The case $\Omega=0$ is immediate.

\subsection{Estimates at the intermediate scales}\label{sec:middle}

We now turn to the proof of \lemref{lem:middle}. Recall that $I_j=[2^j,2^{j+1})$ and
$K_t^\eta(z)=\frac{\eta(z/|z|)}{t|z|}\chi_{[t,2t)}(|z|).$

Starting at the angle $-\pi/4$, divide $S^1$ into four half-open arcs $\Gamma$ of equal length.
For $t\in I_j$ and $r=2^j$, we expand $B_{j-s}$ and write
\begin{align*}
 \mathcal Q_{i,r}&=\{Q\in\mathcal Q:2^{-s_i}r\le\ell(Q)\le r/R_0\},\\
 V_\Gamma(x,t)&=\sum_{i\ge0}m_i\sum_{Q\in\mathcal Q_{i,r}}
       K_t^{\Omega_i\chi_\Gamma}*b_Q(x),\qquad V(x,t)=\sum_\Gamma V_\Gamma(x,t).
\end{align*}
By the triangle inequality in $\mathcal H$, it suffices to prove \eqref{eq:middle-target} for each $V_\Gamma$.

Fix $\Gamma$ and rotate the coordinate axes through an integer multiple of $\pi/2$ so that the positive horizontal axis bisects $\Gamma$.
The bad cubes remain parallel to the coordinate axes, and the directions in $\Gamma$ admit the parametrization
\begin{align*}
 \theta(\tau)=\frac{(1,\tau)}{\sqrt{1+\tau^2}},\qquad
 -1\le\tau<1,\qquad d\sigma=\frac{d\tau}{1+\tau^2}.
\end{align*}
Set $\omega_i(\tau)=\Omega_i(\theta(\tau))$ and extend $\omega_i$ by zero outside this interval. By \eqref{eq:layers},
\begin{align*}
 \|\omega_i\|_{L^1(d\tau)}
 =\int_\Gamma |\Omega_i(\theta)|\,\frac{d\sigma(\theta)}{\theta_1^2}
 \le 2\|\Omega_i\|_{L^1(S^1)}\le1,\qquad
 \|\omega_i\|_\infty\le2^{s_i/16}.
\end{align*}
We shall also write $K_t^\eta$ for the kernel on an annular sector when $\eta$ is a function of the slope.
Since all rays with directions in $\Gamma$ point into the right half-plane, we set, for $z=(u,v)$,
\begin{align*}
 K_t^\eta(u,v)=
 \begin{cases}
 \displaystyle\frac{\eta(v/u)}{t|z|}\chi_{[t,2t)}(|z|),&u>0,\\[4pt]
 0,&u\le0 .
 \end{cases}
\end{align*}
Thus $K_t^{\Omega_i\chi_\Gamma}=K_t^{\omega_i}$ in the rotated coordinates.

We first outline the proof of \lemref{lem:middle}.
Taking absolute values in the expression for $V_\Gamma$ gives
\begin{align*}
 |V_\Gamma(x,t)|\le \sum_{i\ge0}m_i\sum_{Q\in\mathcal Q_{i,r}}K_t^{|\omega_i|}*|b_Q|(x).
\end{align*}
Fix $i$ and $Q$, and consider the contribution of a single bad cube. By Young's inequality and
\eqref{eq:CZ},
\begin{align*}
 \big\|K_t^{|\omega_i|}*|b_Q|\big\|_2^2
	&\le \|K_t^{|\omega_i|}\|_2^2\|b_Q\|_1^2\lesssim r^{-2}\|\omega_i\|_\infty
	\|\omega_i\|_1\|b_Q\|_1^2\lesssim 2^{s_i/16}
	\left(\frac{\ell(Q)}{r}\right)^2\lambda\|b_Q\|_1 .
\end{align*}
When $r$ is close to $R_0\ell(Q)$, the factor $2^{s_i/16}$
in this bound cannot be controlled by \eqref{eq:layers}.
On the other hand, the equivalence
\begin{align*}
 Q\in\mathcal Q_{i,r}
\quad\Longleftrightarrow\quad
R_0\ell(Q)\le r\le 2^{s_i}\ell(Q)
\end{align*}
shows that each bad cube occurs at no more than $s_i-9$ dyadic scales. A gain of $1/s_i$ at each scale would thus allow us to sum over the scales.
To this end, in \lemref{lem:select-sum} we select a set of directions for each $y\in Q$.
We denote the corresponding weight by
$0\le\gamma_{i,r,Q,y}\le|\omega_i|$. The contribution of the selected rays
\begin{align*}
 F_Q(x,t)=\int_Q K_t^{\gamma_{i,r,Q,y}}(x-y)|b_Q(y)|\,dy
\end{align*}
satisfies
\begin{align*}
 \|F_Q(\cdot,t)\|_2^2
\lesssim\frac{\lambda\|b_Q\|_1}{s_i},
\qquad
\sum_r\sum_{Q\in\mathcal Q_{i,r}}
\sup_{r\le t<2r}\|F_Q(\cdot,t)\|_2^2
\lesssim\lambda\|f\|_1,
\end{align*}
while an exceptional set and an error term in $L^1(\mathcal H)$ account for the remaining rays.

Next we consider the sum over all bad cubes. For fixed $i,r,t$, we write
$Q\sim Q'$ if $2Q\cap2Q'\ne\varnothing$. In the expansion of $\|\sum_Q F_Q\|_2^2$,
the bound on the number of neighbors in \eqref{eq:CZ} and the Cauchy--Schwarz inequality
reduce the cross terms for neighboring cubes to the preceding estimate for a single cube.

For nonneighboring cubes $Q,Q'$ and points $y\in Q$, $y'\in Q'$, we have
$|y-y'|\ge\frac{\ell(Q)+\ell(Q')}{2} \ge 2^{-s_i}r.$
To exploit this separation, we introduce cancellation in the slope variable.
Set $a_i=2^{-6s_i}$ and decompose $\gamma=\gamma_{i,r,Q,y}$ as
\begin{align*}
 \gamma=(\gamma-P_{a_i}\gamma)+P_{a_i}\gamma,
\qquad
P_{a_i}\gamma
=\sum_{\substack{J\text{ dyadic}\\ |J|=a_i}}
\left(\frac1{|J|}\int_J\gamma(\tau)\,d\tau\right)\chi_J .
\end{align*}
Thus, for each dyadic interval $J$ of length $a_i$, we have
$\int_J(\gamma-P_{a_i}\gamma)(\tau)\,d\tau=0.$
For the oscillatory parts $\alpha$ and $\beta$ corresponding to $y$ and $y'$, respectively,
we use this cancellation in the proof of \lemref{lem:cancel-sum} to obtain
\begin{align*}
 &\left|\int_{\mathbb R^2}
	K_t^\alpha(x-y)\overline{K_t^\beta(x-y')}\,dx\right|\lesssim
	\frac{2^{s_i/8}}{r^2}
	\left(\frac{a_i r}{|y-y'|}\right)^{1/2}
	\chi_{\{|y-y'|\le8r\}}
	\lesssim\frac{2^{-s_i/2}}{r^2}
	\chi_{\{|y-y'|\le8r\}} .
\end{align*}
This gives a summable bound for the cross terms of the oscillatory part associated with nonneighboring cubes.

Finally, for the grid averages, observe that
$0\le P_{a_i}\gamma_{i,r,Q,y} \le P_{a_i}|\omega_i|,$
where the right-hand side is independent of $r,Q,y$.
If $v/u$ and $\tau$ lie in the same grid interval of length $a_i$, then on the support of the kernel we have
\begin{align*}
 r/8\le u\le8r,\qquad |v-\tau u|\le a_i u .
\end{align*}
The lower bound on the horizontal distance allows us to estimate averages over annular sectors at sufficiently separated scales from a common center.
This observation leads to the estimate in \lemref{lem:avg-sum},
\begin{align*}
 \left\|
\left(\sum_j\mathcal B_j^2\right)^{1/2}
\right\|_{1,\infty}
\lesssim\|f\|_1\sum_i m_i\sqrt{s_i}
\lesssim\|f\|_1,
\end{align*}
where $\mathcal B_j$ is a common upper bound for the total contribution
of the grid averages over all bad cubes at scale $j$.

\subsection{Ray selection for a single bad cube}

Write $d\mu_Q(y)=|b_Q(y)|\,dy$ and $\gamma_i=|\omega_i|$. Throughout this section, let $\psi$ be a nonnegative cutoff
in $C_c^\infty((1/8,8))$ with $\psi=1$ on $[1/4,5]$. For $\gamma\ge0$, set
\begin{align*}
 L_r^\gamma(u,v)=r^{-2}\psi(u/r)\gamma(v/u)\chi_{\{u>0\}} .
\end{align*}
On the support of $K_t^\gamma$, the conditions $r\le t<2r$ and $|v|\le u$ imply
$r/\sqrt2\le u<4r$. Hence $0\le K_t^\gamma\le L_r^\gamma$.

Fix $i,Q$ and take the center of $Q$ as the origin. Let $x=(x_1,x_2)\in\mathbb R^2$ and $y=(y_1,y_2)\in Q$.
On the support of the kernel, the slope $\tau=(x_2-y_2)/(x_1-y_1)$ determines the line
\begin{align*}
 x_2=\tau x_1+b_\tau(y),\qquad b_\tau(y)=y_2-\tau y_1 .
\end{align*}
Lines with nearby slopes and intercepts lie in a common narrow strip over a certain range of horizontal distances (see \Fig{fig:selection-rays}).
If the total weight of these lines is too large relative to the area of the strip, we include the strip in the exceptional set.

\begin{lemma}\label{lem:select-sum}
For each $i,Q$ one can choose a measurable set $Z_{i,Q}$ and, for every $r$ such that $Q\in\mathcal Q_{i,r}$,
a weight $0\le\gamma_{i,r,Q,y}(\tau)\le\gamma_i(\tau)$ jointly measurable in $(y,\tau)$ and a nonnegative function $T_{i,r,Q}$ with the following properties. Set
\begin{align*}
 U_{i,r,Q}(x)=\int L_r^{\gamma_{i,r,Q,y}}(x-y)\,d\mu_Q(y).
\end{align*}
If $x\notin Z_{i,Q}$ and $r\le t<2r$, then
\begin{align*}
 K_t^{\gamma_i}*\mu_Q(x)\le
 \int K_t^{\gamma_{i,r,Q,y}}(x-y)\,d\mu_Q(y)+T_{i,r,Q}(x).
\end{align*}
Write $Z=\bigcup_{i,Q}Z_{i,Q}$ and $T(x,t)=\sum_{i,j}m_i\chi_{I_j}(t)
\sum_{Q\in\mathcal Q_{i,2^j}}T_{i,2^j,Q}(x)$. These choices can be made so that
\begin{align}\label{eq:delayed}
\begin{gathered}
 |Z|\lesssim \|f\|_1/\lambda,\qquad \|T\|_{L^1(\mathcal H)}\lesssim \|f\|_1,\qquad\sum_r\sum_{Q\in\mathcal Q_{i,r}}\|U_{i,r,Q}\|_2^2\lesssim\lambda\|f\|_1
 \qquad(i\ge0).
\end{gathered}
\end{align}
\end{lemma}
\begin{proof}
Fix $i,Q$ and use the coordinates introduced above. Write $\ell=\ell(Q)$,
$d\mu=|b_Q|\,dy$ and $M=\mu(Q)$. By \eqref{eq:CZ} and \eqref{eq:layers}, we may take $h=C_0\lambda$ so that
\begin{align*}
 M\le h\ell^2,\qquad \|\gamma_i\|_1\le1,\qquad
 \|\gamma_i\|_\infty\le A:=2^{s_i/16},\qquad R_0\ell\le r\le2^{s_i}\ell .
\end{align*}

\smallskip\noindent\emph{Construction of the exceptional set.}
Define a measure on the slope-intercept plane by
\begin{align*}
 \rho(V)=\int_Q\int_{-1}^1\chi_V(\tau,b_\tau(y))\gamma_i(\tau)\,d\tau\,d\mu(y),
 \qquad \rho(\mathbb R^2)=M\|\gamma_i\|_1\le M.
\end{align*}
Let $\sigma$ decrease by successive halvings from $2^{s_i}\ell$ to $R_0\ell/s_i^3$. Start with
$A_{2^{s_i+1}\ell}=\mathbb R^2$ and $\rho_{2^{s_i+1}\ell}=\rho$.
At each step, let $\mathcal V_\sigma$ be the family of maximal squares $V=J\times I$ satisfying
\begin{align*}
 \rho_{2\sigma}(V)>hs_i\sigma D,
\end{align*}
where $V$ is a half-open dyadic square of side length $D$ in the $(\sigma\tau,b)$ coordinates.
Thus $\sigma J$ and $I$ are both dyadic intervals of length $D$.
Since $D<M/(hs_i\sigma)$, every square satisfying this condition lies in a maximal one. Set
\begin{align*}
 A_\sigma=A_{2\sigma}\setminus\bigcup_{V\in\mathcal V_\sigma}V,\qquad
 \rho_\sigma=\chi_{A_\sigma}\rho,\qquad
 \Delta_\sigma=\rho(A_{2\sigma}\setminus A_\sigma).
\end{align*}
Then $\sum_\sigma\Delta_\sigma\le M$, and the remaining mass of each dyadic square of side length $d$ is at most
$hs_i\sigma d$. Given $D>0$, choose a dyadic number $d$ with $D<d\le2D$. Covering $J\times I$ in the scaled coordinates by at most four such squares gives
\begin{align}\label{eq:selection-density}
 \rho_\sigma(J\times I)\le8hs_i\sigma D
 \qquad(\sigma|J|\le D,\ |I|\le D,\ J,I\text{ arbitrary intervals}).
\end{align}

For $V\in\mathcal V_\sigma$, set
\begin{align*}
 Z_V=\bigcup_{(\tau,b)\in V}\{(u,\tau u+b):0\le u\le9\sigma\},
 \qquad Z_{i,Q}=\bigcup_\sigma\bigcup_{V\in\mathcal V_\sigma}Z_V .
\end{align*}
At horizontal coordinate $u$, the vertical section of $Z_V$ has length $|I|+u|J|$. Hence
\begin{align*}
 |Z_V|=\int_0^{9\sigma}(D+uD/\sigma)\,du
 =\tfrac{99}{2}\sigma D\le\frac{50}{hs_i}\rho_{2\sigma}(V).
\end{align*}
Since the maximal squares at each step are pairwise disjoint,
$|Z_{i,Q}|\le\tfrac{50}{hs_i}\sum_\sigma\Delta_\sigma\le\tfrac{50M}{hs_i}$.

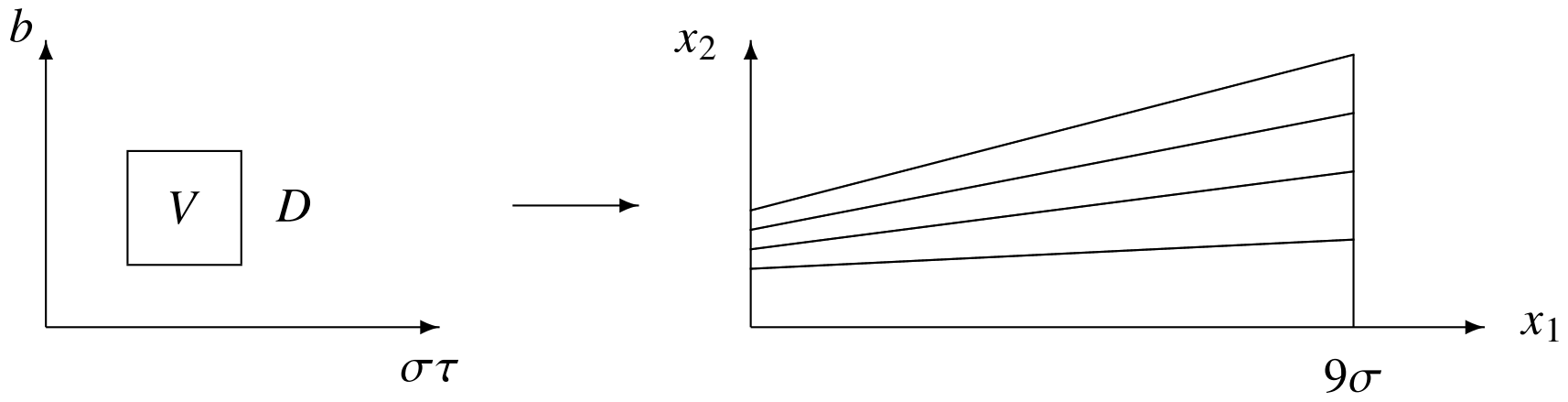
\begin{figure}[htb]
	\centering\small
	\setlength{\unitlength}{1pt}
	\begin{picture}(329,78)
		\put(12,12){\vector(1,0){81}}\put(12,12){\vector(0,1){59}}
		\put(7,74){\makebox(0,0){$b$}}\put(91,3){\makebox(0,0){$\sigma\tau$}}
		\put(29,25){\framebox(23,23){$V$}}
		\put(59,37){\makebox(0,0)[l]{$D$}}
		\put(108,37){\vector(1,0){26}}
		\put(157,12){\vector(1,0){151}}\put(157,12){\vector(0,1){59}}
		\put(146,70){\makebox(0,0){$x_2$}}\put(320,12){\makebox(0,0){$x_1$}}
		\qbezier(157,24)(219,27)(281,30)
		\qbezier(157,28)(219,36)(281,44)
		\qbezier(157,32)(219,44)(281,56)
		\qbezier(157,36)(219,52)(281,68)
		\put(281,12){\line(0,1){56}}
		\put(281,2){\makebox(0,0){$9\sigma$}}
	\end{picture}
	\caption{A square of side length $D$ in the parameter plane determines a family of lines. At horizontal coordinate $x_1$, their vertical spread is at most $D+x_1D/\sigma$.}
	\label{fig:selection-rays}
\end{figure}

\smallskip\noindent\emph{The error term.}
Fix $r$. Since $r/8<x_1-y_1<8r$ and $|y_1|\le\ell/2\le r/2048$,
we have $r/16\le x_1\le9r$ on the support of the kernel. Thus, at scale $r$, the contribution of all lines removed at steps $\sigma\ge r$
is supported in $Z_{i,Q}$. Set
\begin{align*}
 \gamma_y^{(\sigma)}(\tau)=\gamma_i(\tau)\chi_{A_\sigma}(\tau,b_\tau(y)),\qquad
 \gamma_{i,r,Q,y}=\gamma_y^{(r/s_i^3)} .
\end{align*}
We choose $\sigma=r/s_i^3$ to reduce the factor $hs_i\sigma$ in \eqref{eq:selection-density} to $hr/s_i^2$.
We include the contribution of the lines removed at steps $r/s_i^3\le\sigma<r$ in the error term
\begin{align*}
 T_r(x):=T_{i,r,Q}(x)=\int L_r^{\gamma_y^{(r)}-\gamma_y^{(r/s_i^3)}}(x-y)\,d\mu(y).
\end{align*}
Since the sets $A_\sigma$ are Borel and $A_{r/s_i^3}\subset A_r$, the weights are jointly measurable and $T_r\ge0$.
On $Z_{i,Q}^c$, the pointwise estimate in the lemma now follows from $K_t^\eta\le L_r^\eta$ for $\eta\ge0$.
The change of variables $x=y+u(1,\tau)$ gives $dx=u\,du\,d\tau$. Writing $c_\psi=\int_0^\infty v\psi(v)\,dv$, we obtain
\begin{align*}
 \|T_r\|_1=c_\psi\rho(A_r\setminus A_{r/s_i^3})
 =c_\psi\!\sum_{r/s_i^3\le\sigma<r}\Delta_\sigma,\qquad
 \sum_r\|T_r\|_1\le3c_\psi\log_2 s_i\sum_\sigma\Delta_\sigma\lesssim M\log s_i,
\end{align*}
since each $\sigma$ occurs only for $\sigma<r\le s_i^3\sigma$.

\smallskip\noindent\emph{The $L^2$ estimate for the selected rays.}
Set $\sigma=r/s_i^3$ and write $U_r=U_{i,r,Q}$. The substitution $y:=(u,b+\tau u)$ gives
\begin{align*}
 d\rho_\sigma=q_\sigma(\tau,b)\,d\tau\,db,\qquad
 q_\sigma(\tau,b)=\chi_{A_\sigma}(\tau,b)\gamma_i(\tau)
 \int_{\mathbb R}|b_Q(u,b+\tau u)|\,du .
\end{align*}
In the integral defining $U_r$, set $y_1=u$ and $y_2=x_2-\tau(x_1-u)$.
Since $|dy_2|=(x_1-u)\,d\tau$ and $0<x_1-u\le8r$, it follows that
\begin{align*}
 U_r(x)\lesssim r^{-1}\chi_{[r/16,9r]}(x_1)
 \int q_\sigma(\tau,x_2-\tau x_1)\,d\tau .
\end{align*}
Expanding the square, write $P=(\tau,b)$ and $P'=(\tau',b')$, where $b=x_2-\tau x_1$ and $b'=x_2-\tau'x_1$.
Using $b-b'=x_1(\tau'-\tau)$ and $db\,db'=|\tau-\tau'|\,dx$, we obtain
\begin{align}\label{eq:selection-energy}
 \begin{aligned}
 \|U_r\|_2^2
 &\lesssim \iint_{\frac r{16}|\tau-\tau'|\le|b-b'|\le9r|\tau-\tau'|}
 \frac{d\rho_\sigma(P)\,d\rho_\sigma(P')}{r^2|\tau-\tau'|}\\
 &=\sum_{D\in2^{\mathbb Z}}\iint_{\mathcal E_D}
 \underbrace{\frac{1}{r^2|\tau-\tau'|}}_{\displaystyle\asymp\,1/(rD)}
 \,d\rho_\sigma(P)\,d\rho_\sigma(P').
 \end{aligned}
\end{align}
Here $\mathcal E_D$ is the part of the domain of integration in the first line on which $D\le|b-b'|<2D$.
On $\mathcal E_D$ we have $D/(9r)\le|\tau-\tau'|<32D/r$. The diagonal $\tau=\tau'$ has measure zero.

Write $\mathcal T_u(P):=\{y\in Q:|b_\tau(y)-b|\le u\}$ and $m_u(P)=\mu(\mathcal T_u(P))$.
Set
\begin{align*}
 \mathcal R_D(P):=\{P':(P,P')\in\mathcal E_D,\ m_{D/4}(P)\le m_{D/4}(P')\}.
\end{align*}
Since $\mathcal E_D$ is invariant under interchange of $P$ and $P'$, it follows from \eqref{eq:selection-energy} and Tonelli's theorem that
\begin{align*}
 \|U_r\|_2^2
 \lesssim\sum_D\frac1{rD}\iint_{\mathcal E_D}d\rho_\sigma(P')\,d\rho_\sigma(P)
 \le 2\int\sum_D\frac{\rho_\sigma(\mathcal R_D(P))}{rD}\,d\rho_\sigma(P).
\end{align*}

Fix $P$. If $P'\in\mathcal R_D(P)$, then for every $y\in Q$ we have
\begin{align*}
 |b_\tau(y)-b_{\tau'}(y)|=|y_1||\tau-\tau'|\le16D\ell/r\le D/64 .
\end{align*}
Thus, if $y\in\mathcal T_{D/4}(P')$, then
$D/4<D-D/4-D/64\le |b_\tau(y)-b|\le2D+D/4+D/64<4D$.
Writing $m=m_{D/4}(P)$ and $n=m_{4D}(P)$, we obtain (see \Fig{fig:strip-inclusion})
\begin{align*}
 \mathcal T_{D/4}(P')\subset\mathcal T_{4D}(P)\setminus\mathcal T_{D/4}(P),
 \qquad m\le m_{D/4}(P')\le n-m .
\end{align*}
\begin{figure}[htbp]
	\centering
	\begin{tikzpicture}[>=stealth,font=\small]
		\definecolor{bandblue}{RGB}{29,82,151}
		\definecolor{bandred}{RGB}{180,60,22}
		\definecolor{slicegreen}{RGB}{0,119,101}

		\begin{scope}[x=.094cm,y=1.32cm]
			\node at (0,2.82) {Parameter plane};
			\foreach \sx in {-1,1}{
				\foreach \sy in {-1,1}{
					\begin{scope}[xscale=\sx,yscale=\sy]
						\fill[bandblue!13] ({1/9},1)--(16,1)--(32,2)--({2/9},2)--cycle;
						\draw[bandblue!70] ({2/9},2)--({1/9},1)--(16,1)--(32,2);
						\draw[bandblue!70,dashed] ({2/9},2)--(32,2);
					\end{scope}
				}
			}
			\draw[->,black!65] (-35,0)--(36,0) node[right] {$X$};
			\draw[->,black!65] (0,-2.23)--(0,2.36) node[above left] {$Y$};
			\foreach \x in {-32,-16,16,32}
			\draw (\x,.045)--(\x,-.045) node[below,font=\scriptsize] {$\x$};
			\foreach \y in {-2,-1,1,2}
			\node[left,font=\scriptsize] at (-32,\y) {$\y$};
			\draw[slicegreen,densely dashed] (12,-2.18)--(12,2.18)
			node[above,text=slicegreen,font=\scriptsize] {$X=12$};
			\foreach \s in {-1,1}{
				\draw[slicegreen,line width=2pt] (12,\s)--(12,{2*\s});
				\fill[slicegreen] (12,\s) circle (1.6pt);
				\draw[slicegreen,fill=white] (12,{2*\s}) circle (1.6pt);
			}
			\fill[bandblue] (0,0) circle (1.8pt) node[below left] {$P$};
			\fill[bandred] (12,1.5) circle (2pt) node[right] {$P'$};
			\node at (0,-2.82) {$X=\dfrac{r(\tau'-\tau)}D,\quad Y=\dfrac{b'-b}D$};
		\end{scope}

		\begin{scope}[xshift=8.15cm,x=.4cm,y=.4cm]
			\node at (0,9.3) {Lines and strips in $Q$};
			\pgfmathsetmacro{\shiftY}{3/512}
			\fill[black!8] (-8,-5)--(8,-3)--(8,5)--(-8,3)--cycle;
			\foreach \s in {-1,1}{
				\draw[dashed,black!55] (-8,{-1+4*\s})--(8,{1+4*\s});
				\fill[slicegreen!24] (-8,{-1-\shiftY+\s})--(8,{1+\shiftY+\s})
				--(8,{1+\shiftY+2*\s})--(-8,{-1-\shiftY+2*\s})--cycle;
			}
			\foreach \leftY/\rightY/\col/\point in
			{-1/1/bandblue/P,{.5-\shiftY}/{2.5+\shiftY}/bandred/P'}{
				\fill[\col!38] (-8,{\leftY-.25})--(8,{\rightY-.25})
				--(8,{\rightY+.25})--(-8,{\leftY+.25})--cycle;
				\draw[\col,thick] (-8,{\leftY}) node[left] {$\point$}--(8,{\rightY});
			}
			\draw[black!70] (-8,-8) rectangle (8,8);
			\node[anchor=north west] at (-8,8) {$Q$};
			\draw[<->,thin] (0,0)--(0,1.5)
			node[midway,left,inner sep=1.6pt,font=\scriptsize] {$|b'-b|$};
			\fill[bandred] (4,{2+\shiftY/2}) circle (1.8pt) node[above left] {$y$};
			\node at (0,-9.3) {$b'=b_{\tau'}(y)\ \Longleftrightarrow\ y_2=\tau'y_1+b'$};
		\end{scope}
		\draw[->,black!60,thick] (3.78,0)--(4.24,0);

		\begin{scope}[yshift=-4.55cm,font=\footnotesize]
			\fill[black!12] (-3.1,-.1) rectangle (-2.65,.1);
			\node[right] at (-2.58,0) {$\mathcal T_{4D}(P)$, mass $n$};
			\fill[bandblue!38] (1.32,-.1) rectangle (1.77,.1);
			\node[right] at (1.84,0) {$\mathcal T_{D/4}(P)$, mass $m$};
			\fill[bandred!38] (5.93,-.1) rectangle (6.38,.1);
			\node[right] at (6.45,0) {$\mathcal T_{D/4}(P')$, mass $m_{D/4}(P')$};
		\end{scope}
	\end{tikzpicture}
	\caption{For fixed $P$, the four trapezoids on the left represent the parameters $P'$ such that $(P,P')\in\mathcal E_D$.
		At a fixed slope $\tau'$, the two green segments correspond to the two green strips on the right.
		For the red point $P'\in\mathcal R_D(P)$, we have $m_{D/4}(P')\ge m$.
		The narrow red and blue strips are disjoint and both lie in the wider gray strip. Hence
		$2m\le m+m_{D/4}(P')\le n$.}
	\label{fig:strip-inclusion}
\end{figure}
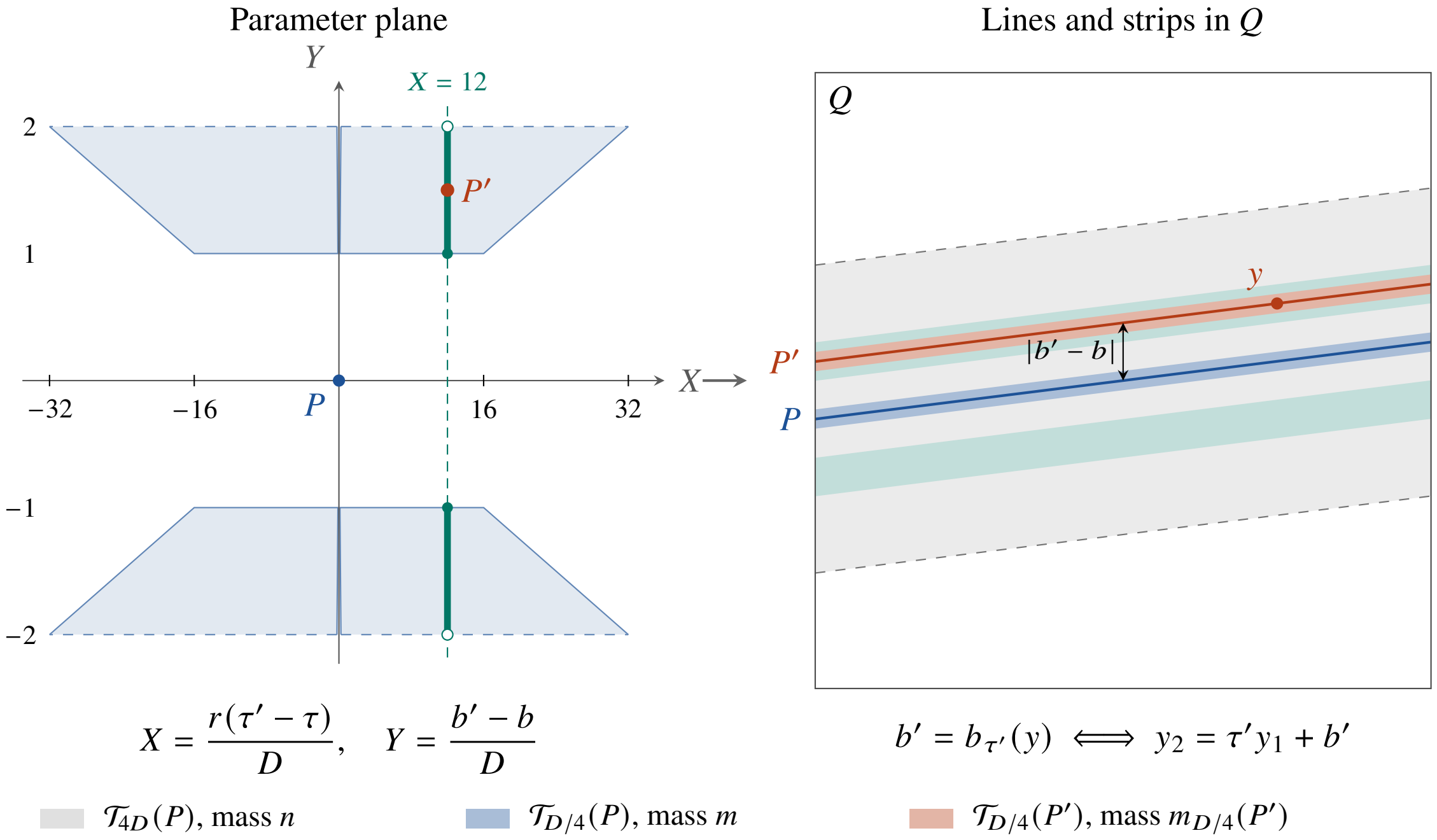

By the preceding inclusion and the bounds $\rho_\sigma\le\rho$ and $\gamma_i\le A$, we have
\begin{align*}
 \rho_\sigma(\mathcal R_D(P))
\le\int_{|\tau'-\tau|\le32D/r}\gamma_i(\tau')\,
\mu\{y:(\tau',b_{\tau'}(y))\in\mathcal R_D(P)\}\,d\tau'
\le \frac{64AD}{r}(n-m).
\end{align*}
On the other hand, $\mathcal R_D(P)$ lies in a rectangle of side lengths $64D/r$ and $4D$.
In the $(\sigma\tau',b')$ coordinates the side lengths are $64\sigma D/r$ and $4D$,
both at most $64D$. Hence \eqref{eq:selection-density} gives
$\rho_\sigma(\mathcal R_D(P))\lesssim hs_i\sigma D=\frac{hrD}{s_i^2}.$
Dividing both bounds by $rD$ and setting $B=hr^2/(As_i^2)$, we obtain
\begin{align*}
 \frac{\rho_\sigma(\mathcal R_D(P))}{rD}
\lesssim \min\left\{\frac{A(n-m)}{r^2},\frac h{s_i^2}\right\}
=\frac h{s_i^2}\min\left\{1,\frac{n-m}{B}\right\}.
\end{align*}

If $\mathcal R_D(P)\ne\varnothing$, then $2m\le n$, so
$B+n\le B+2(n-m)\le3\max\{B,n-m\}$. It follows that
\begin{align*}
 \min\left\{1,\frac{n-m}{B}\right\}
=\frac{n-m}{\max\{B,n-m\}}
\le\frac{3(n-m)}{B+n}
\le 3\int_{B+m}^{B+n}\frac{ds}{s}
=3\log\frac{B+n}{B+m}.
\end{align*}
Consequently,
\begin{align*}
 \frac{\rho_\sigma(\mathcal R_D(P))}{rD}
\lesssim\frac h{s_i^2}\log\frac{B+n}{B+m}.
\end{align*}
This estimate also holds when $\mathcal R_D(P)=\varnothing$, since the left-hand side is then zero.

Group the scales $D=2^k$ according to the residue class of $k$ modulo $4$.
Consecutive scales in each group are $D$ and $16D$, and $(16D)/4=4D$.
Thus the sum telescopes over any consecutive sequence $D_j=16^jD_0$ in a group, giving
\begin{align*}
 \sum_{j=0}^{N}
\log\frac{B+m_{4D_j}(P)}{B+m_{D_j/4}(P)}
=
\log\frac{B+m_{4D_N}(P)}{B+m_{D_0/4}(P)}
\le\log(1+M/B).
\end{align*}
All terms are nonnegative. Passing to the limit and summing over the four groups gives
\begin{align*}
 \sum_D\frac{\rho_\sigma(\mathcal R_D(P))}{rD}
\lesssim\frac{4h}{s_i^2}\log(1+M/B).
\end{align*}

Integrating in $P$ and using $\rho_\sigma(\mathbb R^2)\le M\le hr^2$ and $A=2^{s_i/16}$, we obtain
\begin{align*}
 \|U_r\|_2^2\lesssim \frac{hM}{s_i^2}\log(1+M/B)
 \le\frac{hM}{s_i^2}\log(1+2^{s_i/16}s_i^2)\lesssim\frac{hM}{s_i}.
\end{align*}
Returning to the original coordinates and writing $M_Q=\|b_Q\|_1$, we have proved that
\begin{align}\label{eq:selection}
 |Z_{i,Q}|\lesssim\frac{M_Q}{h s_i},\qquad
 \sum_{r:\,Q\in\mathcal Q_{i,r}}\|T_{i,r,Q}\|_1\lesssim M_Q\log s_i,\qquad
 \|U_{i,r,Q}\|_2^2\lesssim\frac{hM_Q}{s_i}.
\end{align}
Each $Q$ occurs for exactly $s_i-9$ radii. Using $\sum_Q M_Q\le2\|f\|_1$,
$\|\chi_{I_j}\|_{\mathcal H}=\sqrt{\log 2}$ and \eqref{eq:layers}, we conclude that
\begin{align*}
 |Z|&\lesssim h^{-1}\sum_Q M_Q\sum_i s_i^{-1}\lesssim\|f\|_1/\lambda,\\
 \|T\|_{L^1(\mathcal H)}
 &\lesssim\sum_Q M_Q\sum_i m_i\log s_i
 \lesssim\|f\|_1\sum_i m_i\sqrt{s_i}\lesssim\|f\|_1,\\
 \sum_r\sum_{Q\in\mathcal Q_{i,r}}\|U_{i,r,Q}\|_2^2
 &\lesssim\sum_Q(s_i-9)\frac{hM_Q}{s_i}\lesssim\lambda\|f\|_1 .\qedhere
\end{align*}
\end{proof}

\subsection{Cross terms}\label{subsec:cross}

Fix $i$, $r=2^j$ and $t\in I_j$. For $Q\in\mathcal Q_{i,r}$, set
\begin{align*}
 F_Q(x,t)=\int_Q K_t^{\gamma_{i,r,Q,y}}(x-y)\,d\mu_Q(y),
\qquad U_Q=U_{i,r,Q}.
\end{align*}
By Lemma~\ref{lem:select-sum}, $0\le F_Q(\cdot,t)\le U_Q$.
We write $Q\sim Q'$ if $2Q\cap2Q'\ne\varnothing$, allowing $Q=Q'$.
Expanding the square, we obtain
\begin{align*}
 \left\|\sum_Q F_Q(\cdot,t)\right\|_2^2
=\sum_{Q\sim Q'}\langle F_Q,F_{Q'}\rangle
+\sum_{Q\not\sim Q'}\langle F_Q,F_{Q'}\rangle .
\end{align*}

\smallskip\noindent\emph{Neighboring cubes.}
The bound on the number of neighbors in \eqref{eq:CZ}, the Cauchy--Schwarz inequality
and the estimate $0\le F_Q\le U_Q$ give
\begin{align*}
 \sum_{Q\sim Q'}|\langle F_Q,F_{Q'}\rangle|\lesssim\sum_Q\|U_Q\|_2^2 .
\end{align*}
Since $\int_{I_j}dt/t=\log 2$, integration over $t\in I_j$ followed by summation in $j$
and an application of \eqref{eq:delayed} yield
\begin{align*}
 \sum_j\int_{I_j}
\sum_{\substack{Q,Q'\in\mathcal Q_{i,2^j}\\ Q\sim Q'}}
|\langle F_Q,F_{Q'}\rangle|\,\frac{dt}{t}
\lesssim \sum_r\sum_{Q\in\mathcal Q_{i,r}}\|U_{i,r,Q}\|_2^2
\lesssim \lambda\|f\|_1 .
\end{align*}

If $Q\not\sim Q'$, then for $y\in Q$ and $y'\in Q'$ we have
\begin{align*}
 d:=|y-y'|\ge \frac{\ell(Q)+\ell(Q')}{2}\ge 2^{-s_i}r.
\end{align*}
The size and support conditions on the two kernels alone give the bound
$C2^{s_i/8}r^{-2}\chi_{\{d\le8r\}}$ for their correlation integral.
On the other hand, every bad cube $Q'\in\mathcal Q_{i,r}$ meeting $B(y,8r)$
is contained in $B(y,10r)$. By the disjointness of the bad cubes and \eqref{eq:CZ},
\begin{align*}
 \sum_{Q'\in\mathcal Q_{i,r}}\mu_{Q'}(B(y,8r))
\lesssim \lambda r^2.
\end{align*}
This gives the upper bound
$C2^{s_i/8}\lambda\sum_{Q\in\mathcal Q_{i,r}}\mu_Q(Q)$
for the contribution of nonneighboring cubes.
Since each bad cube occurs for at most $s_i-9$ radii, summing this estimate over the scales
would leave a factor of $(s_i-9)2^{s_i/8}$.

To obtain the necessary decay, we introduce cancellation in the slope variable.
Let $a_i=2^{-6s_i}$, write $\mathcal D_a=\{[na,(n+1)a):n\in\mathbb Z\}$ and define
\begin{align*}
 (P_a\gamma)(v)
=\sum_{J\in\mathcal D_a}\chi_J(v)\,\frac1a\int_J\gamma(w)\,dw .
\end{align*}
For $\gamma=\gamma_{i,r,Q,y}$, write
$\alpha_{i,r,Q,y}=(I-P_{a_i})\gamma_{i,r,Q,y}$ and
$\gamma_{i,r,Q,y}=\alpha_{i,r,Q,y}+P_{a_i}\gamma_{i,r,Q,y}$.
Then $\alpha_{i,r,Q,y}$ has integral zero on each grid interval of length $a_i$, and
$0\le P_{a_i}\gamma_{i,r,Q,y}\le P_{a_i}\gamma_i$.
We first make this decomposition in the kernel and then expand the square for the oscillatory part.
We treat the grid averages separately by a weak type estimate. Set
\begin{align*}
 D_{i,r,Q}(x,t)=\int_Q K_t^{\alpha_{i,r,Q,y}}(x-y)\,d\mu_Q(y).
\end{align*}

\begin{lemma}\label{lem:cancel-sum}
For $t\in I_j$, let $D_i(x,t)=\sum_{Q\in\mathcal Q_{i,2^j}}D_{i,2^j,Q}(x,t)$. Then
\begin{align}\label{eq:D}
 \|D_i\|_{L^2(\mathcal H)}^2\lesssim\lambda\|f\|_1,\qquad
 \left\|\sum_i m_iD_i\right\|_{L^2(\mathcal H)}
       \lesssim(\lambda\|f\|_1)^{1/2}.
\end{align}
\end{lemma}
\begin{proof}
Fix $i$. We first estimate the cross terms that arise upon expanding the square at each scale.
For $r=2^j$ and $t\in I_j$, abbreviate $D_Q=D_{i,r,Q}(\cdot,t)$ and $U_Q=U_{i,r,Q}$.
In what follows, all cubes belong to $\mathcal Q_{i,r}$.

We first show that subtracting the grid average preserves the $L^2$ estimate
for a single cube. Write $a=a_i$, $\gamma_y=\gamma_{i,r,Q,y}$ and $(u,v)=x-y$.
If $r/8<u<8r$ and $v/u\in J\in\mathcal D_a$, then
\begin{align*}
 v\in uJ,\qquad |uJ|=au\ge ar/8,\qquad
uJ-v\subset[-au,au]\subset[-8ar,8ar].
\end{align*}
The change of variables $h=uw-v$ gives
\begin{align*}
 L_r^{P_a\gamma_y}(u,v)
	=\frac{1}{a}\int_J L_r^{\gamma_y}(u,uw)\,dw=\frac{1}{au}\int_{uJ-v}L_r^{\gamma_y}(u,v+h)\,dh\le\frac{8}{ar}\int_{-8ar}^{8ar}L_r^{\gamma_y}(u,v+h)\,dh .
\end{align*}
Since $\pm1\in a\mathbb Z$, the function $P_a\gamma_y$ is also supported in $[-1,1]$. Hence
\begin{align*}
 |K_t^{\gamma_y-P_a\gamma_y}|
\le K_t^{\gamma_y}+K_t^{P_a\gamma_y}
\le L_r^{\gamma_y}+L_r^{P_a\gamma_y}.
\end{align*}
Substituting these bounds into the definition of $D_Q$ and using Tonelli's theorem, we obtain
\begin{align*}
 |D_Q(x)|
	&\le U_Q(x)+\int_Q L_r^{P_a\gamma_y}(x-y)\,d\mu_Q(y)\\
	&\lesssim U_Q(x)+\frac{1}{16ar}\int_{-8ar}^{8ar}
	\left[\int_Q L_r^{\gamma_y}(x_1-y_1,x_2+h-y_2)\,d\mu_Q(y)\right]\,dh\\
	&=U_Q(x)+\frac{1}{16ar}\int_{-8ar}^{8ar} U_Q(x_1,x_2+h)\,dh .
\end{align*}
Minkowski's inequality and the translation invariance of the $L^2$ norm give
$\|D_Q\|_2\lesssim\|U_Q\|_2$.
It follows from the bound on the number of neighbors in \eqref{eq:CZ} and the Cauchy--Schwarz inequality that
\begin{align*}
 \sum_{Q\sim Q'}|\langle D_Q,D_{Q'}\rangle|
\le \frac12\sum_{Q\sim Q'}\bigl(\|D_Q\|_2^2+\|D_{Q'}\|_2^2\bigr)
\lesssim \sum_Q\|U_Q\|_2^2 .
\end{align*}

Now let $Q\not\sim Q'$ and take $y\in Q$ and $y'\in Q'$. Then
\begin{align*}
 d:=|y-y'|\ge\frac{\ell(Q)+\ell(Q')}{2}\ge 2^{-s_i}r>ar.
\end{align*}
Let $\alpha=\alpha_{i,r,Q,y}$ and $\beta=\alpha_{i,r,Q',y'}$.
Both functions are supported in $[-1,1]$ and have integral zero on each grid interval in the slope variable.
Moreover, by \eqref{eq:layers}, $|\alpha|,|\beta|\le A:=2^{1+s_i/16}$. We claim that
\begin{align}\label{eq:BV}
	\left|\int_{\mathbb R^2}
	K_t^\alpha(x-y)\overline{K_t^\beta(x-y')}\,dx\right|
	\lesssim A^2r^{-2}
	\left(\frac{ar}{d}\right)^{1/2}\chi_{\{d\le8r\}} .
\end{align}
Wherever both kernels are nonzero, $d\le |x-y|+|x-y'|<4t<8r$.
To reduce the estimate to unit scale, set
\begin{align*}
 X=\frac{x-y}{r},\qquad
(p,q)=\frac{y'-y}{r},\qquad
\vartheta=\frac tr,\qquad
d_0=\frac dr=\sqrt{p^2+q^2}.
\end{align*}
Then $1\le\vartheta<2$ and
\begin{align*}
 x-y=rX,\qquad x-y'=r(X-(p,q)),\qquad dx=r^2\,dX.
\end{align*}
For $X_1>0$, the definition of the kernel gives
\begin{align*}
 K_t^\eta(rX)
	&=\frac{1}{tr|X|}
	\chi_{[t,2t)}(r|X|)
	\eta\left(\frac{X_2}{X_1}\right)=\frac{1}{r^2\vartheta|X|}
	\chi_{[\vartheta,2\vartheta)}(|X|)
	\eta\left(\frac{X_2}{X_1}\right)=r^{-2}K_\vartheta^\eta(X).
\end{align*}
For $X_1\le0$, both sides vanish. Thus
\begin{align*}
 &\int_{\mathbb R^2}
	K_t^\alpha(x-y)\overline{K_t^\beta(x-y')}\,dx=\int_{\mathbb R^2}
	r^{-2}K_\vartheta^\alpha(X)
	\overline{r^{-2}K_\vartheta^\beta(X-(p,q))}
	\,r^2\,dX\\
	&=r^{-2}\int_{\mathbb R^2}
	K_\vartheta^\alpha(X)
	\overline{K_\vartheta^\beta(X-(p,q))}\,dX.
\end{align*}
Since $ar/d=a/d_0$, it suffices to show that
\begin{align*}
 \left|\int_{\mathbb R^2}
K_\vartheta^\alpha(X)
\overline{K_\vartheta^\beta(X-(p,q))}\,dX\right|
\lesssim A^2\left(\frac{a}{d_0}\right)^{1/2}.
\end{align*}

We integrate first along a ray emanating from $(p,q)$.
Once the slope $v$ of this ray is fixed, the factor $\beta(v)$ in the second kernel is constant.
Writing $z=X_1$ and $b=q-pv$, we have
\begin{align*}
 X=(z,vz+b),\qquad s=\frac{X_2}{X_1}=v+\frac bz,\qquad
\frac{ds}{dz}=-\frac b{z^2}.
\end{align*}
As $X$ moves along the ray, $|b|$ determines the rate of change of the slope $s$
(see Figure~\ref{fig:angular-correlation}).
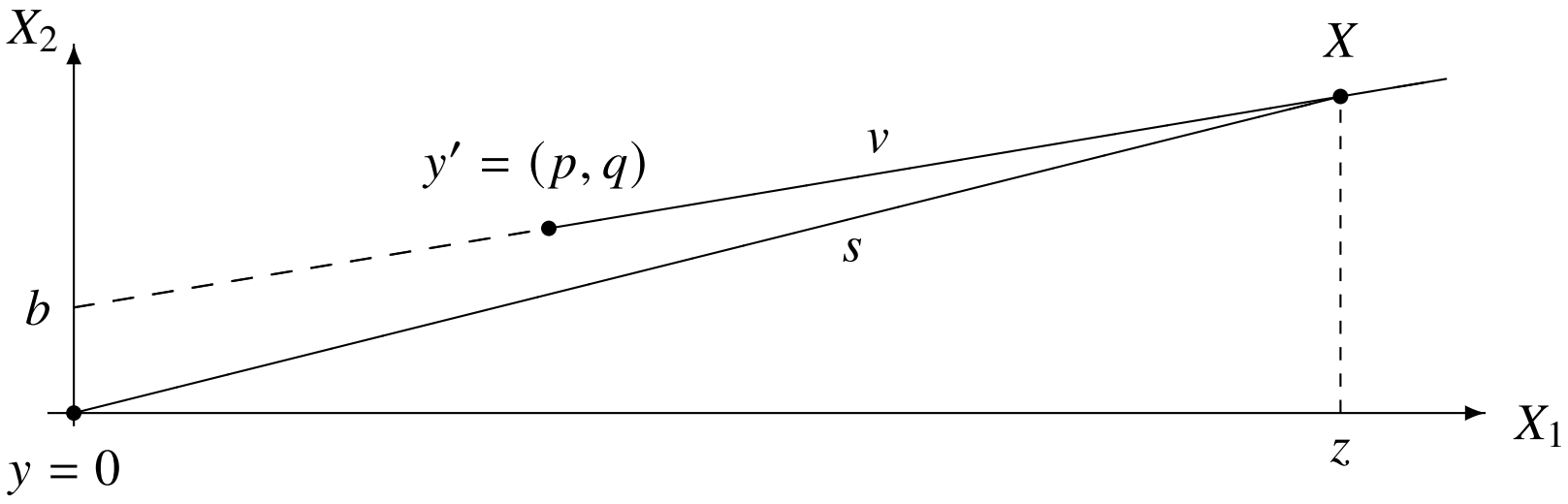
\begin{figure}[htb]\centering\small
	\setlength{\unitlength}{.9mm}
	\begin{picture}(127,36)(-11,-6)
		\put(-2,0){\vector(1,0){109}}\put(109,-1){\makebox(0,0)[l]{$X_1$}}
		\put(0,-1){\vector(0,1){29}}\put(-1,29){\makebox(0,0)[r]{$X_2$}}
		\put(0,0){\line(4,1){96}}
		\multiput(0,8)(3,.5){12}{\qbezier(0,0)(.75,.125)(1.5,.25)}
		\put(36,14){\line(6,1){68}}
		\multiput(96,0)(0,2){12}{\line(0,1){1}}
		\put(0,0){\circle*{1.2}}\put(-.8,-2.8){\makebox(0,0)[t]{$y=0$}}
		\put(36,14){\circle*{1.3}}\put(35,17){\makebox(0,0)[b]{$y'=(p,q)$}}
		\put(96,24){\circle*{1.3}}\put(96,27){\makebox(0,0)[b]{$X$}}
		\put(59,13.2){\makebox(0,0)[t]{$s$}}\put(61,19.7){\makebox(0,0)[b]{$v$}}
		\put(96,-2){\makebox(0,0)[t]{$z$}}\put(-1.6,8){\makebox(0,0)[r]{$b$}}
	\end{picture}\par
	\caption{Fix the slope $v$ of the ray from the second source point.
	As $X$ moves along the upper line, the slope $s$ of the line joining the origin to $X$
	satisfies $ds/dz=-b/z^2$.}
	\label{fig:angular-correlation}
\end{figure}

Wherever both kernels are nonzero, $z=X_1>0$ and $z-p=X_1-p>0$.
Since $\alpha$ and $\beta$ are supported in $[-1,1]$ and $1\le\vartheta<2$, we have
\begin{align*}
 |s|,|v|\le1,\qquad
1\le |X|,|X-(p,q)|<4.
\end{align*}
It follows that
\begin{align*}
 z=\frac{|X|}{\sqrt{1+s^2}},\qquad
z-p=\frac{|X-(p,q)|}{\sqrt{1+v^2}},
\end{align*}
and hence
\begin{align*}
 \frac1{\sqrt2}\le z,z-p\le4.
\end{align*}
Write $I=[1/\sqrt2,4]$ and set
\begin{align*}
 h_\vartheta(R)
=\frac1{\vartheta R}\chi_{[\vartheta,2\vartheta)}(R)
\quad(R>0),
\qquad h_\vartheta(R)=0\quad(R\le0).
\end{align*}

Recalling that $b=q-pv$, we make the change of variables
\begin{align*}
 X_1=z,\qquad X_2=q+v(z-p)=vz+b.
\end{align*}
The Jacobian is
\begin{align*}
 \left|\frac{\partial(X_1,X_2)}{\partial(z,v)}\right|
=\left|\begin{matrix}
	1&0\\
	v&z-p
\end{matrix}\right|
=z-p.
\end{align*}
Moreover,
\begin{align*}
 \begin{aligned}
	|X|&=\sqrt{z^2+(vz+b)^2},\\
	|X-(p,q)|&=(z-p)\sqrt{1+v^2},
\end{aligned}
\qquad
\begin{aligned}
	\frac{X_2}{X_1}&=v+\frac bz,\\
	\frac{X_2-q}{X_1-p}&=v.
\end{aligned}
\end{align*}
Thus the correlation integral at unit scale takes the form
\begin{align*}
 &\int_{\mathbb R^2}
	K_\vartheta^\alpha(X)
	\overline{K_\vartheta^\beta(X-(p,q))}\,dX=\int_{-1}^1\overline{\beta(v)}
	\int_I W_v(z)
	\alpha\left(v+\frac bz\right)\,dz\,dv,
\end{align*}
where
\begin{align*}
 W_v(z)
	=\chi_I(z)\chi_I(z-p)(z-p) h_\vartheta\left(\sqrt{z^2+(vz+b)^2}\right)
	h_\vartheta\left((z-p)\sqrt{1+v^2}\right).
\end{align*}

In what follows, $\operatorname{TV}$ denotes the total variation on the real line.
To justify the integration by parts below, we first verify that
\begin{align*}
 \|W_v\|_1+\operatorname{TV}(z^2W_v)\lesssim1.
\end{align*}
Indeed, since $1\le\vartheta<2$,
\begin{align*}
 \|h_\vartheta\|_\infty
=\frac1{\vartheta^2}\le1,\qquad
\operatorname{TV}(h_\vartheta)
=\frac2{\vartheta^2}\le2.
\end{align*}
Write
\begin{align*}
 R_1(z)=\sqrt{z^2+(vz+b)^2},\qquad
R_2(z)=(z-p)\sqrt{1+v^2}.
\end{align*}
Since
\begin{align*}
 \frac{d}{dz}R_1(z)^2
=2(1+v^2)z+2vb,\qquad
R_2'(z)=\sqrt{1+v^2}>0,
\end{align*}
$R_1$ has at most two intervals of monotonicity, and $R_2$ is increasing. Consequently,
\begin{align*}
 \operatorname{TV}(h_\vartheta\circ R_1)
	&\le2\operatorname{TV}(h_\vartheta)\le4,\quad\operatorname{TV}(h_\vartheta\circ R_2)
	&\le\operatorname{TV}(h_\vartheta)\le2.
\end{align*}
Applying the inequality
\begin{align*}
 \operatorname{TV}(fg)
\le\|f\|_\infty\operatorname{TV}(g)
+\|g\|_\infty\operatorname{TV}(f)
\end{align*}
to the product
\begin{align*}
 z^2W_v(z)
=z^2\chi_I(z)\,(z-p)\chi_I(z-p)\,
(h_\vartheta\circ R_1)(z)
(h_\vartheta\circ R_2)(z),
\end{align*}
we obtain $\operatorname{TV}(z^2W_v)\lesssim1$.
Also, since $\operatorname{supp}W_v\subset I$,
\begin{align*}
 \|W_v\|_1\le |I|\|W_v\|_\infty\lesssim1.
\end{align*}

Since $\alpha$ has mean zero on each grid interval, its primitive
$G(s)=\int_{-\infty}^s\alpha(w)\,dw$ vanishes at every grid point.
Thus $\|G\|_\infty\le aA$. For $b\ne0$,
$\frac{d}{dz}G(v+b/z)=-bz^{-2}\alpha(v+b/z)$ almost everywhere.
Extend $z^2W_v(z)$ by zero outside $I$ and denote its distributional derivative
on $\mathbb R$ by $d(z^2W_v)$. This measure includes the jumps at both endpoints of $I$.
Integration by parts gives
\begin{align*}
 \left|\int_I W_v(z)\alpha(v+b/z)\,dz\right|
=\frac1{|b|}\left|\int_I G(v+b/z)\,d\bigl(z^2W_v(z)\bigr)\right|
\lesssim \frac{aA}{|b|}.
\end{align*}
The bound $|\alpha|\le A$ also gives the estimate $CA$ directly.
Thus the inner integral is bounded in absolute value by $CA\min\{1,a/|b|\}$,
with the bound understood as $CA$ when $b=0$.

When $|b|$ is small, we compensate for the weaker bound by estimating the measure of
the corresponding set of slopes. For $\eta>0$, let
\begin{align*}
 E_\eta=\{v\in[-1,1]:|q-pv|\le\eta\}.
\end{align*}
If $\eta\ge d_0/2$, then
\begin{align*}
 |E_\eta|\le2\le\frac{4\eta}{d_0}.
\end{align*}
If $\eta<d_0/2$ and $E_\eta\ne\varnothing$, take any $v\in E_\eta$.
Since
\begin{align*}
 d_0\le |p|+|q|
\le 2|p|+|q-pv|
\le 2|p|+\eta,
\end{align*}
we have $|p|\ge d_0/4$. Hence
\begin{align*}
 E_\eta
=[-1,1]\cap
\left[\frac qp-\frac{\eta}{|p|},
\frac qp+\frac{\eta}{|p|}\right],
\qquad
|E_\eta|\le\frac{2\eta}{|p|}
\le\frac{8\eta}{d_0}.
\end{align*}
We conclude that $|E_\eta|\lesssim\eta/d_0$ for all $\eta>0$.

Splitting the integral over $E_\eta$ and its complement, we obtain
\begin{align*}
 \int_{-1}^1\min\left\{1,\frac{a}{|q-pv|}\right\}\,dv
	&\le \int_{E_\eta}1\,dv
	+\int_{[-1,1]\setminus E_\eta}
	\frac{a}{|q-pv|}\,dv\le |E_\eta|+\frac{2a}{\eta}\lesssim\frac{\eta}{d_0}+\frac{a}{\eta}.
\end{align*}
Choosing $\eta=\sqrt{ad_0}$ to balance the two terms on the right gives
\begin{align*}
 \int_{-1}^1\min\left\{1,\frac{a}{|q-pv|}\right\}\,dv
\lesssim\left(\frac{a}{d_0}\right)^{1/2}.
\end{align*}
Combining this with the bound for the inner integral and $\|\beta\|_\infty\le A$,
and rescaling, we obtain
\begin{align*}
 \left|\int_{\mathbb R^2}
	K_t^\alpha(x-y)\overline{K_t^\beta(x-y')}\,dx\right|
	&\lesssim A^2r^{-2}
	\left(\frac{a}{d_0}\right)^{1/2}
	\chi_{\{d\le8r\}}=A^2r^{-2}
	\left(\frac{ar}{d}\right)^{1/2}
	\chi_{\{d\le8r\}}.
\end{align*}
This proves \eqref{eq:BV}.

Since $a=2^{-6s_i}$ and $d\ge2^{-s_i}r$, we have
$A^2\sqrt{ar/d}\lesssim 2^{s_i/8}2^{-5s_i/2}\lesssim2^{-s_i/2}$.
Both kernels are bounded and compactly supported, so we may integrate first in $x$
in the expression for $\langle D_Q,D_{Q'}\rangle$.
Applying \eqref{eq:BV} and the local mass estimate
$\sum_{Q'}\mu_{Q'}(B(y,8r))\lesssim\lambda r^2$ established before the lemma, we get
\begin{align*}
 \sum_{Q\not\sim Q'}|\langle D_Q,D_{Q'}\rangle|
	&\lesssim 2^{-s_i/2}r^{-2}\sum_Q\int_Q
	\sum_{Q'}\mu_{Q'}(B(y,8r))\,d\mu_Q(y)\lesssim 2^{-s_i/2}\lambda\sum_Q\mu_Q(Q).
\end{align*}
For fixed $r$, the areas of the cubes have a uniform positive lower bound.
Since $|O|<\infty$, only finitely many cubes occur in the expansion of the square.
Each cube occurs at no more than $s_i-9$ scales. Combining the two estimates for the cross terms,
integrating in $t\in I_j$ and summing in $j$, we obtain from
$\int_{I_j}dt/t=\log2$, \eqref{eq:delayed} and \eqref{eq:CZ} that
\begin{align*}
 \|D_i\|_{L^2(\mathcal H)}^2
\lesssim \sum_r\sum_{Q\in\mathcal Q_{i,r}}\|U_{i,r,Q}\|_2^2
+s_i 2^{-s_i/2}\lambda\sum_{Q\in\mathcal Q}\mu_Q(Q)
\lesssim \lambda\|f\|_1 .
\end{align*}
Finally, $\sum_i m_i\lesssim1$ by \eqref{eq:layers}.
Minkowski's inequality applied to the sum over the levels now gives \eqref{eq:D}.
\end{proof}

\subsection{Grid averages and annular sectors}

In the preceding lemma, \eqref{eq:D} controls the difference between the function
and its average on each grid interval in the slope variable.
The remaining term $P_{a_i}\gamma_{i,r,Q,y}$ is nonnegative and bounded above by
$P_{a_i}\gamma_i$, which is independent of $r,Q,y$.
If two rays emanate from the same point and their slopes differ by at most $a_i$,
then at a horizontal distance $u\asymp r$ their vertical separation is at most $a_i u$.
We retain the annular support of the kernel and use the geometry of annular sectors
together with a square function estimate over the scales to control the grid averages.

\begin{lemma}\label{lem:avg-sum}
Let $t\in I_j$ and $r=2^j$. Then
\begin{align*}
 0\le\sum_i m_i\sum_{Q\in\mathcal Q_{i,r}}
 \int_Q K_t^{P_{a_i}\gamma_{i,r,Q,y}}(x-y)\,d\mu_Q(y)\le \mathcal B_j(x),
\end{align*}
where the nonnegative functions $\mathcal B_j$ satisfy
\begin{align}\label{eq:background}
 \left\|\left(\sum_j \mathcal B_j^2\right)^{1/2}\right\|_{1,\infty}\lesssim \|f\|_1 .
\end{align}
\end{lemma}

\begin{proof}
If $y\in Q$ and $\ell(Q)=2^k$, then
\begin{align*}
 Q\in\mathcal Q_{i,2^j}\quad\Longleftrightarrow\quad
 k+10\le j\le k+s_i .
\end{align*}
Set $J_i(y)=[k+10,k+s_i]\cap\mathbb Z$ for such $y$ and $J_i(y)=\varnothing$ on $O^c$.
For $\eta\ge0$ we have $K_t^\eta\le L_{2^j}^\eta$.
Since grid averaging preserves order and $\sum_Qd\mu_Q=|b(y)|\,dy$, we may take
\begin{align*}
 \mathcal B_j(x)=\sum_i m_i\int_{\{y:j\in J_i(y)\}}
 L_{2^j}^{P_{a_i}\gamma_i}(x-y) |b(y)|\,dy .
\end{align*}
More generally, let $b\in L^1(\mathbb R^2)$ and $m_i\ge0$,
and let $\gamma_i\ge0$ be supported in $[-1,1]$ with $\|\gamma_i\|_1\le1$.
Suppose that $J_i(y)$ are finite intervals of integers with measurable endpoints
and $\#J_i(y)\le N_i$, and that $0<a_i\le1$ are dyadic numbers. We shall prove that
\begin{align}\label{eq:angular}
 \left\|\left(\sum_j \mathcal B_j^2\right)^{1/2}\right\|_{1,\infty}
 \lesssim \|b\|_1\sum_i m_i\sqrt{N_i+1+\log(1/a_i)} .
\end{align}
For the choices of $J_i(y)$ and $a_i$ made above,
$\#J_i(y)\le s_i-9$ and $\log(1/a_i)=6s_i\log2$.
In \eqref{eq:angular} these two quantities are added before taking the square root,
giving precisely the weight $\sqrt{s_i}$ in \eqref{eq:layers}.

We may assume that $\sum_i m_i\sqrt{N_i+1+\log(1/a_i)}<\infty$.
First restrict the sum to $|j|\le n$, replacing each $J_i(y)$ by its intersection
with $[-n,n]$ and retaining the same notation.
Making the change of variables $(u,v)=r(s,s\tau)$ and using the fact that grid averaging
preserves the integral, we obtain
\begin{align*}
 \|L_r^{P_{a_i}\gamma_i}\|_1
 =\int_0^\infty s\psi(s)\,ds\int_{\mathbb R}P_{a_i}\gamma_i(\tau)\,d\tau
 \lesssim 1 .
\end{align*}
Given $\kappa>0$, write
\begin{align*}
 V_n(x)=\left(\sum_{|j|\le n}\mathcal B_j(x)^2\right)^{1/2},
 \qquad F_\kappa=\{x:V_n(x)>\kappa\}.
\end{align*}
Since $\kappa|F_\kappa|\le\sum_{|j|\le n}\|\mathcal B_j\|_1
\lesssim(2n+1)\|b\|_1\sum_i m_i$, we have $|F_\kappa|<\infty$.
We may assume that $|F_\kappa|>0$. Set $g_j=\mathcal B_j/V_n$ on $F_\kappa$
for $|j|\le n$ and $g_j=0$ otherwise.
Disregarding the null set on which $V_n$ is infinite, we have
\begin{align*}
 \sum_j\mathcal B_jg_j=\chi_{F_\kappa}V_n,\qquad
 \sum_jg_j^2=\chi_{F_\kappa},\qquad
 \sum_j\|g_j\|_2^2=|F_\kappa| .
\end{align*}
In particular, $0\le g_j\le1$. For any measurable subset $F'\subset F_\kappa$,
Tonelli's theorem gives
\begin{align*}
 \kappa|F'|&\le\int_{F'} V_n(x)\,dx=\sum_j\int_{F'}\mathcal B_j(x)g_j(x)\,dx\\
 &=\sum_i m_i\int_{\mathbb R^2} |b(y)|\sum_{j\in J_i(y)}
 \int_{F'}L_{2^j}^{P_{a_i}\gamma_i}(x-y)g_j(x)\,dx\,dy .
\end{align*}
To estimate the inner integral, let
\begin{align*}
 D_{j,\tau,a}=\{(u,v):2^j/8\le u\le8\cdot2^j,\ |v-\tau u|\le au\}.
\end{align*}
If $\tau$ and $v/u$ belong to the same grid interval of length $a$, then $|v/u-\tau|\le a$.
It follows from the definition of $P_a$ and the support condition on $\psi$ that,
for every nonnegative function $\gamma$ supported in $[-1,1]$,
\begin{align*}
 L_{2^j}^{P_a\gamma}(u,v)\lesssim\int_{-1}^1\gamma(\tau)
 \frac{\chi_{D_{j,\tau,a}}(u,v)}{a2^{2j}}\,d\tau .
\end{align*}
Consequently,
\begin{align*}
 \kappa|F'|&\lesssim\sum_i m_i\int_{\mathbb R^2}|b(y)|
 \int_{-1}^1\gamma_i(\tau)S_{F'}(y;\tau,a_i,J_i(y))\,d\tau\,dy,\\
 S_{F'}(y;\tau,a,J)&=\sum_{j\in J}\frac1{a2^{2j}}
 \int_{(y+D_{j,\tau,a})\cap F'}g_j(x)\,dx .
\end{align*}
We first explain the difficulty in estimating these averages directly at $y$.
Enlarge $D_{j,\tau,a}$ slightly by setting
\begin{align*}
 \widetilde D_{j,\tau,a}
 =\{(u,v):2^j/16\le u\le8\cdot2^j,\ |v-\tau u|\le3au\}.
\end{align*}
Write
\begin{align*}
 F_j(x,s)=\int_{1/16}^8 g_j\bigl(x+2^jw(1,s)\bigr)\,dw,\qquad
 W_a F(\tau)=\frac1{6a}\int_{|s-\tau|\le3a}F(s)\,ds .
\end{align*}
The change of variables $z=2^jw(1,s)$ gives $dz=2^{2j}w\,dw\,ds$.
Since $z_1=2^jw\le8\cdot2^j$, we have
\begin{align*}
 W_aF_j(x,\tau)
 =\frac1{6a\,2^j}\int_{\widetilde D_{j,\tau,a}}g_j(x+z)\,\frac{dz}{z_1}
 \ge\frac1{48a\,2^{2j}}\int_{\widetilde D_{j,\tau,a}}g_j(x+z)\,dz .
\end{align*}
To control all directions, grid lengths and intervals of scales simultaneously, set
\begin{align*}
 H(x)=\sup_{J,\tau,a}
 \frac{\sum_{j\in J}W_aF_j(x,\tau)}{\sqrt{\#J+1+\log(1/a)}} ,
\end{align*}
where the supremum is taken over all finite intervals $J$ of integers,
all $|\tau|\le1$ and all dyadic $0<a\le1$.
Since $D_{j,\tau,a}\subset\widetilde D_{j,\tau,a}$,
\begin{align*}
 S_{F'}(y;\tau,a,J)
 \le48\sum_{j\in J}W_aF_j(y,\tau)
 \le48\sqrt{\#J+1+\log(1/a)}\,H(y).
\end{align*}
Substituting this into the estimate for $\kappa|F'|$ and using
$\|\gamma_i\|_1\le1$ and $\#J_i(y)\le N_i$, we obtain
\begin{align*}
 \kappa|F'|
 &\lesssim\sum_i m_i\int_{\mathbb R^2}
 |b(y)|\sqrt{\#J_i(y)+1+\log(1/a_i)}\,H(y)\,dy\\
 &\le\left(\sum_i m_i\sqrt{N_i+1+\log(1/a_i)}\right)
 \int_{\mathbb R^2}|b(y)|H(y)\,dy .
\end{align*}
The difficulty is that \eqref{eq:common-H} below gives
$\|H\|_2^2\lesssim|F_\kappa|$, whereas for any fixed $H\ge0$ we have
\begin{align*}
 \sup_{\substack{h\ge0\\ \|h\|_1=1}}\int_{\mathbb R^2}h(y)H(y)\,dy
 =\|H\|_\infty .
\end{align*}
Thus the $L^2$ estimate for $H$ and the assumption $b\in L^1$ alone
do not suffice to bound the integral by $C\|b\|_1$.

To overcome this difficulty, we move the centers of all the averages at the larger
scales to the same point $x_0\in F'$. If $S_{F'}(y;\tau,a,J)>0$, choose
\begin{align*}
 j_0=\min\left\{j\in J:\int_{(y+D_{j,\tau,a})\cap F'}g_j(x)\,dx>0\right\},
 \qquad x_0\in(y+D_{j_0,\tau,a})\cap F'.
\end{align*}
Choosing the smallest scale with a nonzero contribution ensures that the shift of center
is small relative to the subsequent annular sectors.
As illustrated in Figure~\ref{fig:annulus-shift}, we shall show in the proof of Claim~1 that
\begin{align*}
 j\ge j_0+7\quad\Longrightarrow\quad
 y+D_{j,\tau,a}\subset x_0+\widetilde D_{j,\tau,a}.
\end{align*}

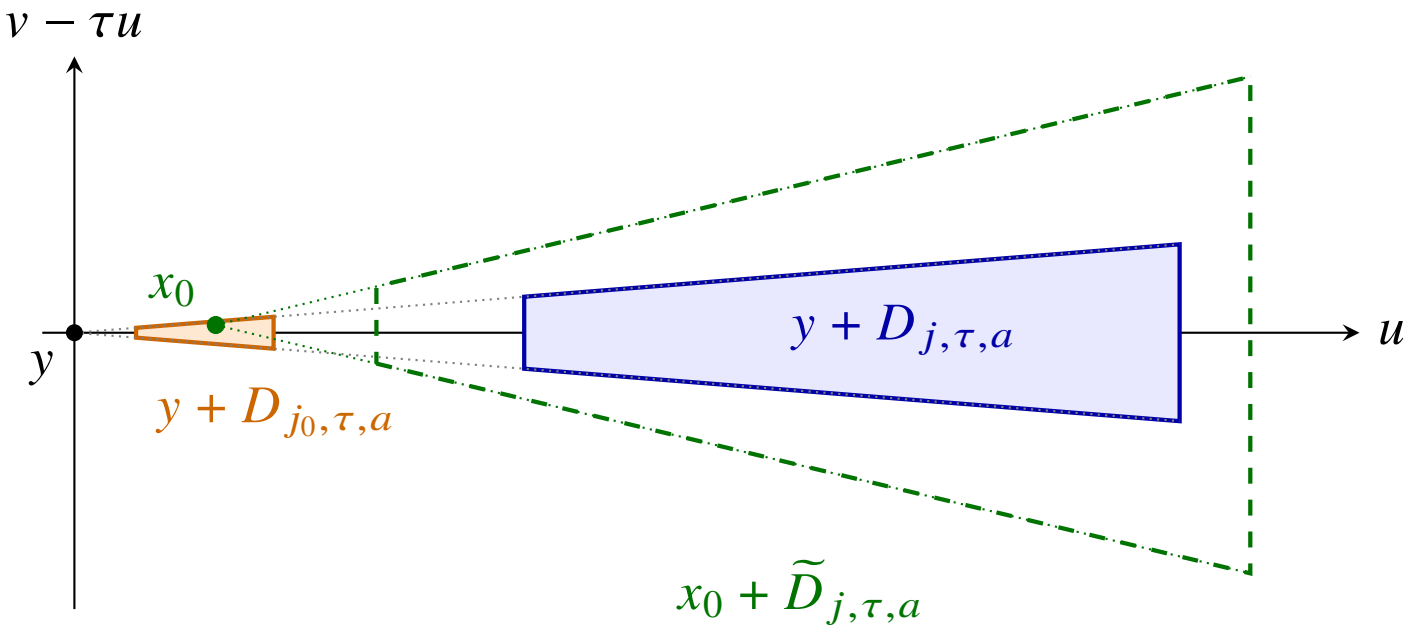
\begin{figure}[!ht]
\centering\small
\begin{tikzpicture}[x=0.85cm,y=0.85cm,>=stealth]
 \draw[->] (-0.25,0)--(10,0) node[right] {$u$};
 \draw[->] (0,-2.15)--(0,2.15) node[above] {$v-\tau u$};
 \filldraw[fill=blue!9,draw=blue!65!black,thick]
 (3.5,-0.28)--(8.6,-0.688)--(8.6,0.688)--(3.5,0.28)--cycle;
 \filldraw[fill=orange!18,draw=orange!80!black,thick]
 (0.48,-0.0384)--(1.55,-0.124)--(1.55,0.124)--(0.48,0.0384)--cycle;
 \draw[green!45!black,thick,dashed]
 (2.35,-0.24)--(9.15,-1.872)--(9.15,1.992)--(2.35,0.36)--cycle;
 \draw[gray,densely dotted] (0,0)--(8.6,0.688) (0,0)--(8.6,-0.688);
 \draw[green!45!black,densely dotted] (1.1,0.06)--(9.15,1.992)
 (1.1,0.06)--(9.15,-1.872);
 \fill (0,0) circle (1.6pt) node[below left] {$y$};
 \fill[green!45!black] (1.1,0.06) circle (1.7pt) node[above left] {$x_0$};
 \node[orange!80!black,anchor=north west] at (0.48,-0.28) {$y+D_{j_0,\tau,a}$};
 \node[blue!65!black] at (6.45,0.02) {$y+D_{j,\tau,a}$};
 \node[green!45!black,anchor=west] at (4.55,-2.02) {$x_0+\widetilde D_{j,\tau,a}$};
\end{tikzpicture}
\caption{In sheared coordinates, $x_0$ is chosen in the intersection of the orange annular
sector with $F'$. For $j\ge j_0+7$, the annular sector bounded by the dashed green lines
contains the blue one.}
\label{fig:annulus-shift}
\end{figure}

\smallskip\noindent\textbf{Claim 1.} For $x_0$ chosen as above, we have
\begin{align*}
 S_{F'}(y;\tau,a,J)\lesssim 1+\sum_{j\in J}W_aF_j(x_0,\tau).
\end{align*}
The constant on the right accounts for the scales $j_0\le j<j_0+7$, of which there are at most seven.

\smallskip\noindent\textbf{Claim 2.} For every $F\in C_c^\infty(\mathbb R)$ and $0<a\le1$, we have
\begin{align*}
 \sup_{\tau\in\mathbb R}|(W_a-W_1)F(\tau)|
 \lesssim\sqrt{1+\log(1/a)}
 \left(\int_{\mathbb R}|\omega||\widehat F(\omega)|^2\,d\omega\right)^{1/2} .
\end{align*}
The multiplier of the difference of the two averages vanishes at frequency zero.
This allows us to use the homogeneous Sobolev seminorm of order $1/2$ in the slope variable.

\smallskip\noindent\textbf{Claim 3.} Let $g_j\in C_c^\infty(\mathbb R^2)$, with only finitely many $g_j$ nonzero.
Writing $f_{j,\omega}(x)=\mathcal F_sF_j(x,\omega)$, we have
\begin{align*}
 \int_{\mathbb R}|\omega|\left\|\sup_J\left|\sum_{j\in J} f_{j,\omega}\right|\right\|_2^2\,d\omega
 \lesssim\sum_j\|g_j\|_2^2,
\end{align*}
where the supremum is over all finite intervals $J$ of integers.

\smallskip
We first show how these claims imply \eqref{eq:angular}. Claims~2 and~3 yield
\begin{align}\label{eq:common-H}
 \|H\|_2^2\lesssim\sum_j\|g_j\|_2^2.
\end{align}
Suppose first that the $g_j$ form a finite sequence of nonnegative smooth functions
of compact support. Using the change of variables $z=2^ju(1,s)$ with
$dz=2^{2j}u\,du\,ds$ and the bound $|\tau|\le1$, we obtain
\begin{align*}
 W_1F_j(x,\tau)\lesssim 2^{-2j}\int_{|z|\le C2^j}g_j(x+z)\,dz
 \lesssim M_{\rm HL}g_j(x) .
\end{align*}
Writing $W_a=W_1+(W_a-W_1)$ and applying the Cauchy--Schwarz inequality and Claim~2, we get
\begin{align*}
 \sum_{j\in J}W_aF_j(x,\tau)
 &\lesssim \sqrt{\#J}\left(\sum_j|M_{\rm HL}g_j(x)|^2\right)^{1/2}\\
 &\quad+\sqrt{1+\log(1/a)}\left(\int_{\mathbb R}|\omega|
 \left|\sum_{j\in J} f_{j,\omega}(x)\right|^2d\omega\right)^{1/2} .
\end{align*}
Dividing by $\sqrt{\#J+1+\log(1/a)}$ and taking the supremum, we obtain
\begin{align*}
 H(x)\lesssim\left(\sum_j |M_{\rm HL}g_j(x)|^2\right)^{1/2}
 +\left(\int_{\mathbb R}|\omega|\sup_J\left|\sum_{j\in J}f_{j,\omega}(x)\right|^2\,d\omega\right)^{1/2} .
\end{align*}
The Hardy--Littlewood maximal theorem and Claim~3 now give \eqref{eq:common-H}.
For general nonnegative $g_j\in L^2$, denote by $K_{j,\tau,a}$ the kernel in the integral
representation of $W_aF_j$ above. For each fixed choice of the parameters, this kernel
is bounded and compactly supported. Hence the average is continuous in $x$.
As a supremum of continuous functions, $H$ is lower semicontinuous and thus measurable.
Choose nonnegative smooth functions $g_j^{(\ell)}$ of compact support converging to $g_j$
in $L^2$, and let $F_j^{(\ell)}$ and $H^{(\ell)}$ be the corresponding functions.
For each $x$ and each choice of the parameters,
\begin{align*}
 \big|W_a(F_j^{(\ell)}-F_j)(x,\tau)\big|
 \le\|K_{j,\tau,a}\|_2\|g_j^{(\ell)}-g_j\|_2\longrightarrow0 .
\end{align*}
Passing to the limit with the parameters fixed and then taking the supremum,
we get $H\le\liminf_{\ell\to\infty}H^{(\ell)}$.
Fatou's lemma gives \eqref{eq:common-H}.

Returning to our original choice of $g_j$, we have $\|H\|_2^2\le C|F_\kappa|$ by \eqref{eq:common-H}.
Take
\begin{align*}
 F'=F_\kappa\cap\{H\le\sqrt{2C}\},\qquad
 |F'|\ge |F_\kappa|-\frac{\|H\|_2^2}{2C}\ge\frac{|F_\kappa|}{2} .
\end{align*}
If $S_{F'}(y;\tau,a,J)>0$, Claim~1 and the fact that $x_0\in F'$ give
\begin{align*}
 S_{F'}(y;\tau,a,J)
 \lesssim 1+\sqrt{\#J+1+\log(1/a)}\,H(x_0)
 \lesssim\sqrt{\#J+1+\log(1/a)} .
\end{align*}
Since the bound is independent of the choice of $x_0$, no measurable selection
of $x_0$ as a function of the parameters is needed.
Substituting into the preceding integral estimate and using $\|\gamma_i\|_1\le1$, we obtain
\begin{align*}
 \frac{\kappa|F_\kappa|}{2}&\le\kappa|F'|\\
 &\lesssim\sum_i m_i\int_{\mathbb R^2} |b(y)|\|\gamma_i\|_1
 \sqrt{\#J_i(y)+1+\log(1/a_i)}\,dy\\
 &\lesssim\|b\|_1\sum_i m_i\sqrt{N_i+1+\log(1/a_i)} .
\end{align*}
Letting $n\to\infty$, using continuity of measure from below and then taking the supremum
over $\kappa>0$, we obtain \eqref{eq:angular}.

It remains to prove the three claims.

\smallskip\noindent\textbf{Proof of Claim 1.}
First consider $j\in J$ with $j\ge j_0+7$. Take any $x\in y+D_{j,\tau,a}$
and write $x-y=(u,v)$ and $x_0-y=(u_0,v_0)$.
By the definitions of the two annular sectors,
\begin{align*}
 0<u_0\le8\cdot2^{j_0}\le8\cdot2^{j-7}=\frac{2^j}{16}\le\frac u2 .
\end{align*}
Thus the horizontal distance from $x_0$ to $x$ satisfies
\begin{align*}
 \frac{2^j}{16}\le\frac u2\le u-u_0\le u\le8\cdot2^j ,
\end{align*}
and the slope satisfies
\begin{align*}
 \left|\frac{v-v_0}{u-u_0}-\tau\right|
 &\le\frac{|v-\tau u|+|v_0-\tau u_0|}{u-u_0}\\
 &\le a\,\frac{u+u_0}{u-u_0}
 \le a\,\frac{u+u/2}{u-u/2}=3a .
\end{align*}
This proves the inclusion in Figure~\ref{fig:annulus-shift}.
The preceding integral estimate for $W_aF_j$ now gives
\begin{align*}
 \frac1{a2^{2j}}\int_{(y+D_{j,\tau,a})\cap F'}g_j(x)\,dx
 \le\frac1{a2^{2j}}\int_{\widetilde D_{j,\tau,a}}g_j(x_0+z)\,dz
 \le48\,W_aF_j(x_0,\tau).
\end{align*}
For $j_0\le j<j_0+7$, the bound $0\le g_j\le1$ gives
\begin{align*}
 \frac1{a2^{2j}}\int_{(y+D_{j,\tau,a})\cap F'}g_j(x)\,dx
 \le\frac1{a2^{2j}}\int_{2^j/8}^{8\cdot2^j}2au\,du
 =64-\frac1{64}.
\end{align*}
Since the terms with $j<j_0$ vanish, the last two estimates prove Claim~1.

\smallskip\noindent\textbf{Proof of Claim 2.}
Following the argument for the critical Sobolev estimate in
Govindan Sheri~\cite[Proposition~2]{Sheri24}, let
$w=\frac16\chi_{[-3,3]}$ and $w_a(s)=a^{-1}w(s/a)$, so that $W_aF=w_a*F$.
Fourier inversion and the Cauchy--Schwarz inequality give
\begin{align*}
 |(W_a-W_1)F(\tau)|
 &\le\int_{\mathbb R}|\widehat w(a\omega)-\widehat w(\omega)||\widehat F(\omega)|\,d\omega\\
 &\le\left(\int_{\mathbb R}\frac{|\widehat w(a\omega)-\widehat w(\omega)|^2}{|\omega|}\,d\omega\right)^{1/2}
 \left(\int_{\mathbb R}|\omega||\widehat F(\omega)|^2\,d\omega\right)^{1/2} .
\end{align*}
Since $\widehat w(\omega)=\sin(6\pi\omega)/(6\pi\omega)$ and $\|\widehat w'\|_\infty\lesssim1$, we have
\begin{align*}
 |\widehat w(a\omega)-\widehat w(\omega)|\lesssim\min\{|\omega|,1,(a|\omega|)^{-1}\} .
\end{align*}
Hence the integral in the first factor is bounded by a constant times
\begin{align*}
 \int_0^1\omega\,d\omega+\int_1^{1/a}\frac{d\omega}{\omega}
 +\int_{1/a}^\infty\frac{d\omega}{a^2\omega^3}\lesssim 1+\log(1/a) .
\end{align*}
This proves Claim~2.

\smallskip\noindent\textbf{Proof of Claim 3.}
Let $\mathcal F_2$ denote the Fourier transform in the second variable.
By the definition of $F_j$ and the change of variables $v=x_2+2^jus$,
\begin{align*}
 f_{j,\omega}(x)
 &=\int_{1/16}^8\int_{\mathbb R}g_j(x+2^ju(1,s))e^{-2\pi is\omega}\,ds\,du\\
 &=\int_{1/16}^8 e^{2\pi ix_2\omega/(2^ju)}
 (\mathcal F_2g_j)\left(x_1+2^ju,\frac{\omega}{2^ju}\right)\frac{du}{2^ju} .
\end{align*}
Fix $\omega\ne0$ and set $\xi=\omega/(2^ju)$.
Since $2^ju=\omega/\xi$ and $|du|/(2^ju)=|d\xi|/(2^j|\xi|)$, Fourier inversion gives
\begin{align*}
 (\mathcal F_2 f_{j,\omega})(x_1,\xi)=
 \frac{\chi_{[1/16,8]}(\omega/(2^j\xi))}{2^j|\xi|}
 (\mathcal F_2g_j)\left(x_1+\frac{\omega}{\xi},\xi\right)\quad(\text{a.e. }\xi\ne0).
\end{align*}
We draw two conclusions from this identity. First, for each fixed $\omega\ne0$,
the Fourier support of the $j$th term in the second variable lies in the band
\begin{align*}
 \Lambda_j\le|\xi|\le128\Lambda_j,\qquad
 \Lambda_j=\frac{|\omega|}{8\cdot2^j},\qquad \Lambda_{j+8}=\frac{\Lambda_j}{256} .
\end{align*}
Thus the frequency bands in each residue class of $j$ modulo $8$ are pairwise separated.
Let $S_c=\sum_{j\equiv c\ (\mathrm{mod}\ 8)} f_{j,\omega}$ for $0\le c\le7$.
Choose $\eta_0\in C_c^\infty(\mathbb R)$ equal to $1$ on $[-128,128]$ and
vanishing for $|\xi|\ge256$. If $m\equiv c\pmod8$, the separation of the bands
(see Figure~\ref{fig:annulus-bands}) gives
\begin{align*}
 \sum_{\substack{j\ge m\\ j\equiv c\ (\mathrm{mod}\ 8)}}f_{j,\omega}
 =\mathcal F_2^{-1}\big[\eta_0(\cdot/\Lambda_m)\mathcal F_2S_c\big] .
\end{align*}

\begin{figure}[htb]
\centering\small
\begin{tikzpicture}[x=0.47cm,y=0.85cm,>=stealth]
 \draw[->] (0,0)--(27,0) node[right] {$|\xi|/\Lambda_m$};
 \foreach \x/\lab in {1/2^{-8},8/2^{-1},9/1,16/2^7,17/2^8,24/2^{15}} {
   \draw (\x,0.08)--(\x,-0.08) node[below=2pt,font=\footnotesize] {$\lab$};
 }
 \filldraw[fill=blue!15,draw=blue!65!black] (1,0.26) rectangle (8,0.77);
 \filldraw[fill=blue!15,draw=blue!65!black] (9,0.26) rectangle (16,0.77);
 \filldraw[fill=orange!18,draw=orange!80!black] (17,0.26) rectangle (24,0.77);
 \node at (4.5,0.51) {$j=m+8$};
 \node at (12.5,0.51) {$j=m$};
 \node at (20.5,0.51) {$j=m-8$};
 \draw[gray,thin] (0,1.00)--(25.5,1.00);
 \node[left] at (0,1.00) {$0$};
 \node[left] at (0,1.62) {$1$};
 \draw[green!45!black,very thick] (0,1.62)--(16,1.62) to[out=0,in=125] (16.5,1.31) to[out=-55,in=180] (17,1.00)--(25.5,1.00);
 \draw[gray,densely dashed] (16,0.8)--(16,1.80) (17,0.8)--(17,1.80);
 \node[green!45!black,anchor=south west] at (1,1.66) {$\eta_0(\xi/\Lambda_m)$};
 \node[green!45!black,anchor=south] at (16.5,1.83) {transition};
\end{tikzpicture}
\caption{The horizontal axis is logarithmic. The gap between consecutive frequency
bands in a residue class allows the smooth cutoff to decrease from $1$ to $0$,
retaining precisely the terms with $j\ge m$ in that class.}
\label{fig:annulus-bands}
\end{figure}
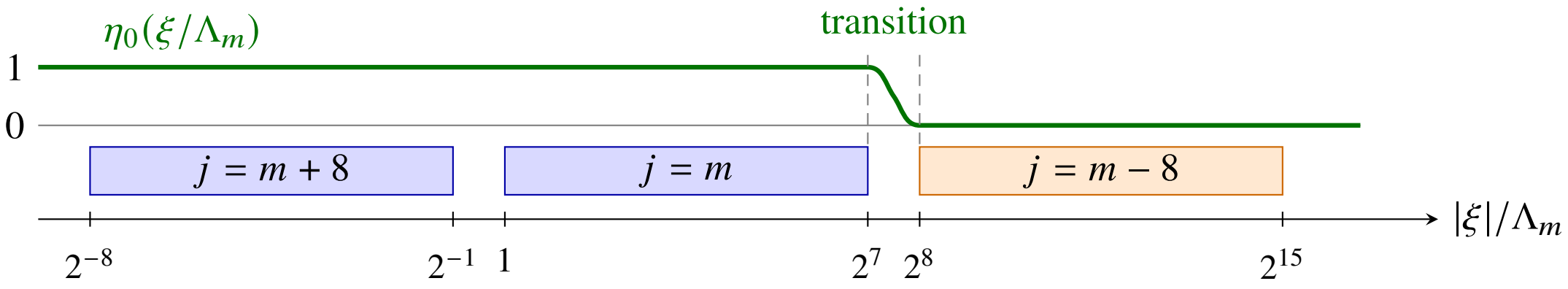

Let $M_2$ be the Hardy--Littlewood maximal operator in the second variable.
Since $|\check\eta_0(v)|\lesssim(1+|v|)^{-2}$ (see~\cite[Corollary~2.1.12]{Graf14}),
\begin{align*}
 \left|\sum_{\substack{j\ge m\\ j\equiv c\ (\mathrm{mod}\ 8)}} f_{j,\omega}\right|
 =\left|\big[\Lambda_m\check\eta_0(\Lambda_m\,\cdot)\big]*_2 S_c\right|
 \lesssim M_2 S_c .
\end{align*}
Within each residue class, a sum over an interval is the difference of two tails.
Thus the one-dimensional maximal theorem~\cite[Theorem~2.5]{Duo01} and
orthogonality within each class give
\begin{align*}
 \left\|\sup_J\left|\sum_{j\in J} f_{j,\omega}\right|\right\|_2^2
 \lesssim\sum_{c=0}^7\|M_2 S_c\|_2^2
 \lesssim\sum_{c=0}^7\|S_c\|_2^2=\sum_j\|f_{j,\omega}\|_2^2 .
\end{align*}
Second, by Plancherel's theorem and translation invariance,
\begin{align*}
 \|f_{j,\omega}\|_2^2=\int_{\mathbb R}
 \frac{\chi_{[1/16,8]}(\omega/(2^j\xi))}{2^{2j}|\xi|^2}
 \|(\mathcal F_2g_j)(\cdot,\xi)\|_{L^2_{x_1}}^2\,d\xi .
\end{align*}
For each $\xi\ne0$, the substitution $\omega=2^j\xi u$ gives
\begin{align*}
 \int_{\mathbb R}\frac{|\omega|\chi_{[1/16,8]}(\omega/(2^j\xi))}{2^{2j}|\xi|^2}\,d\omega
 =\int_{1/16}^8u\,du .
\end{align*}
It follows from Tonelli's theorem and Plancherel's theorem that
\begin{align}\label{eq:angular-band}
 \int_{\mathbb R}|\omega|\|f_{j,\omega}\|_2^2\,d\omega
 =\left(\int_{1/16}^8u\,du\right)\|g_j\|_2^2 .
\end{align}
Combining the two estimates, we obtain
\begin{align*}
 \int_{\mathbb R}|\omega|\left\|\sup_J\left|\sum_{j\in J} f_{j,\omega}\right|\right\|_2^2\,d\omega
 \lesssim\sum_j\int_{\mathbb R}|\omega|\|f_{j,\omega}\|_2^2\,d\omega\lesssim\sum_j\|g_j\|_2^2 .
\end{align*}
This proves Claim~3 and completes the proof of \eqref{eq:angular}.

Finally, take $N_i=s_i-9$ and $a_i=2^{-6s_i}$. By \eqref{eq:CZ} and \eqref{eq:layers},
\begin{align*}
 \left\|\left(\sum_j\mathcal B_j^2\right)^{1/2}\right\|_{1,\infty}
 &\lesssim\|b\|_1\sum_i m_i\sqrt{s_i-8+6s_i\log2}\\
 &\lesssim\|f\|_1\sum_i m_i\sqrt{s_i}\lesssim\|f\|_1 .
\end{align*}
This proves \eqref{eq:background}.
\end{proof}

\subsection{Combining the estimates at intermediate scales}

We now apply Lemmas~\ref{lem:select-sum}, \ref{lem:cancel-sum} and~\ref{lem:avg-sum}
to the same collection of bad cubes. For $x\in(E\cup Z)^c$, $r=2^j$ and $t\in I_j$, we have
\begin{align*}
 |V_\Gamma(x,t)|
 &\le \sum_i m_i\sum_{Q\in\mathcal Q_{i,r}} K_t^{\gamma_i}*\mu_Q(x)\\
 &\le T(x,t)+\sum_i m_i\sum_{Q\in\mathcal Q_{i,r}}
       \int K_t^{\gamma_{i,r,Q,y}}(x-y)\,d\mu_Q(y)\\
 &\le T(x,t)+\left|\sum_i m_iD_i(x,t)\right|+\mathcal B_j(x).
\end{align*}
In the last step we use the decomposition
$\gamma_{i,r,Q,y}=(I-P_{a_i})\gamma_{i,r,Q,y}+P_{a_i}\gamma_{i,r,Q,y}$
and the linearity of the kernel in this factor. For the oscillatory part we first integrate
in $y$ and sum over $Q$ and $i$ before taking absolute values.
For the grid averages we use the nonnegative majorant in Lemma~\ref{lem:avg-sum}.
Since $\int_{I_j}dt/t=\log 2$ for every $j$, we have
\begin{align*}
 \left\|\sum_j\chi_{I_j}(t)\mathcal B_j(x)\right\|_{\mathcal H}
   =\sqrt{\log 2}\left(\sum_j \mathcal B_j(x)^2\right)^{1/2}.
\end{align*}
Taking the $\mathcal H$ norm, applying Chebyshev's inequality and adding the measure
of the common exceptional set, we obtain
\begin{align*}
 \big|\{x\notin E:\|V_\Gamma(x,\cdot)\|_{\mathcal H}>c\lambda\}\big|
 &\lesssim_c |Z|+\frac{\|T\|_{L^1(\mathcal H)}}{\lambda}
 +\frac{\|\sum_i m_iD_i\|_{L^2(\mathcal H)}^2}{\lambda^2}
 +\frac{\|(\sum_j \mathcal B_j^2)^{1/2}\|_{1,\infty}}{\lambda}\\
 &\lesssim_c\|f\|_1/\lambda .
\end{align*}

To justify the preceding sums, we may first restrict them to finitely many levels
and bad cubes and to $|j|\le n$. We explain how to pass to the limit.
If $t\in I_j$ and $t\le |z|<2t$, then $2^j\le|z|<2^{j+2}$ and $1/(t|z|)\le 2/|z|^2$.
Writing $\theta=z/|z|$ and extending $\eta$ by zero outside the sector, we have
\begin{align*}
 \|\chi_{I_j}K_t^\eta(z)\|_{\mathcal H}
 \le 2\sqrt{\log 2}\,|\eta(\theta)|\,|z|^{-2}
       \chi_{[2^j,2^{j+2})}(|z|),\qquad
 \|\chi_{I_j}K_t^\eta\|_{L^1(\mathcal H)}\lesssim\|\eta\|_1.
\end{align*}
The second estimate follows by integration in polar coordinates, since
$\int_{2^j}^{2^{j+2}}d\rho/\rho=\log 4$.
For fixed $n$, Young's inequality gives
\begin{align*}
 \sum_{|j|\le n}\sum_i m_i\sum_{Q\in\mathcal Q_{i,2^j}}
 \|\chi_{I_j}(t)K_t^{\omega_i}*b_Q\|_{L^1(\mathcal H)}
 \lesssim(2n+1)\left(\sum_i m_i\|\omega_i\|_1\right)
                  \left(\sum_Q\|b_Q\|_1\right)<\infty .
\end{align*}
Thus, as we let the finite sets of levels and bad cubes increase to the full index sets, the signed sum
converges in $L^1(\mathcal H)$ to $\chi_{\bigcup_{|j|\le n}I_j}V_\Gamma$.
Passing to a subsequence that converges in $\mathcal H$ for almost every $x$
and applying Fatou's lemma to the indicators of the superlevel sets,
we obtain the same distributional estimate for the sum restricted to $|j|\le n$.
Finally, $\|\chi_{\bigcup_{|j|\le n}I_j}V_\Gamma(x,\cdot)\|_{\mathcal H}\uparrow
\|V_\Gamma(x,\cdot)\|_{\mathcal H}$.
Taking the threshold $c\lambda/4$ for each of the four sectors, we obtain
\begin{align*}
 \big|\{x\notin E:\|V(x,\cdot)\|_{\mathcal H}>c\lambda\}\big|
 \le\sum_\Gamma\big|\{x\notin E:\|V_\Gamma(x,\cdot)\|_{\mathcal H}>c\lambda/4\}\big|
 \lesssim_c\|f\|_1/\lambda .
\end{align*}
This proves \eqref{eq:middle-target}. Since $d\mu_Q=|b_Q(y)|\,dy$,
replacing $b_Q$ by $|b_Q|$ leaves the three lemmas and their application unchanged.
The same limiting argument applies, so \eqref{eq:middle-target} also holds for $V^+$.
This proves Lemma~\ref{lem:middle} and hence Theorem~\ref{thm:main}.

\bigskip
\noindent\textbf{Acknowledgements.}
This research was partially supported by the National Natural Science
Foundation of China (Grant Nos.~12525105 and~12371092) and the
Liaoning Revitalization Talents Program (Grant No.~XLYC2502044).

The second author would also like to express his sincere gratitude
to Professor Jun Cao for his course \emph{AI for Math}, which was
invaluable in helping him learn to use AI efficiently in mathematical
research.

\bigskip
\noindent\textbf{Statement on the use of AI.}
We used GPT 6.3 Astra to help construct the counterexample, derive parts of
the proofs and check calculations and arguments. The model also assisted with language polishing and editing. We take full responsibility for the mathematical content of this paper.

\end{document}